\documentclass{article}
\usepackage{iclr2027_conference,times}
\iclrfinalcopy
\usepackage[utf8]{inputenc} 
\usepackage[T1]{fontenc}    
\usepackage{hyperref}       
\usepackage{graphicx}       
\usepackage{fontawesome5}   
\usepackage{tikz}           
\usetikzlibrary{shapes.callouts,arrows.meta}
\usepackage{needspace}      
\usepackage{subcaption}     
\usepackage{wrapfig}        
\usepackage{placeins}       
\usepackage{url}            
\usepackage{booktabs}       
\usepackage{longtable}      
\usepackage{listings}       
\usepackage{amsmath}        
\usepackage{amsthm}         
\usepackage{amsfonts}       
\usepackage{nicefrac}       
\usepackage{microtype}      
\usepackage{xcolor}         
\usepackage[capitalise,nameinlink,noabbrev]{cleveref} 

\definecolor{aiaddition}{HTML}{1F5AA6}
\definecolor{aieditorial}{HTML}{9A5500}
\DeclareRobustCommand{\AIAddition}[1]{\textcolor{aiaddition}{[AI: #1]}}

\DeclareRobustCommand{\AIEditorial}[1]{\textcolor{aieditorial}{[AI editorial: #1]}}
\makeatletter
\DeclareRobustCommand{\ai}{\@ifnextchar_{\ai@editorialdispatch}{\AIAddition}}
\def\ai@editorialdispatch_editorial#1{\AIEditorial{#1}}
\makeatother

\newtheorem{candidate}{Candidate theorem}

\title{\textsc{Zero}: Programming Long-Horizon Mathematical Research Across Agents and Tools}
\author{Nico Pelleriti\thanks{Correspondence to: \texttt{pelleriti@zib.de}} \quad
Konrad Plato \quad Max Zimmer \quad Sebastian Pokutta\\
Technische Universit\"at Berlin \quad Zuse Institute Berlin\\[0.6em]
\href{https://github.com/ZIB-IOL/zero}{\faGithub\enspace\textbf{Code repository:}\enspace\texttt{github.com/ZIB-IOL/zero}}}
\hypersetup{
  pdftitle={Zero: Programming Long-Horizon Mathematical Research Across Agents and Tools},
  pdfauthor={Nico Pelleriti, Konrad Plato, Max Zimmer, Sebastian Pokutta}
}

\begin{document}

\maketitle
\lhead{Preprint}

\begin{abstract}
We introduce \textsc{Zero}, a new framework for programming long-horizon mathematical research. \textsc{Zero} represents research procedures as executable workflows. A meta-agent constructs and revises these workflows, while a runtime executes them across agents and mathematical tools. Researchers can start from a problem, provide procedural knowledge, or augment an existing research system. \textsc{Zero} lifts an existing system's workflow into its executable representation, where the different stages can be modified, reassigned to different resources, or extended with new capabilities. Across four studies, \textsc{Zero} (i) proves optimality of a previously open discrete-packing instance and finds novel constructions for more than 15 related variants; (ii) improves the state of the art for the five-color almost-coloring problem of the plane, lowering the removed fraction from the previous state-of-the-art value of 3.74\% to below 3.5\%, with the construction validated by exact-arithmetic geometric checks; (iii) resolves two open questions in Lagrangian relaxation; and (iv) extends existing research harnesses with formal verification and open-solver backends. Together, these results suggest a shift from programming individual mathematical agents to programming the mathematical research process itself.
\end{abstract}

\section{Introduction}

AI capabilities for mathematics are rapidly increasing, with AI systems now contributing to research-level mathematical results \citep{openai2026navierstokes,openai2026tenadvances}. Some of these results arise through general-purpose chat interfaces or coding agents \citep{bubeck2025b,feng2026f,zimmer2026}, while others rely on increasingly specialized systems. Evolutionary agents such as AlphaEvolve search for mathematical constructions encoded as programs \citep{novikov2025c}. Mathematical reasoning systems such as Aletheia develop proofs and explanations \citep{feng2026e}. Formal-proving systems produce machine-checked proofs \citep{achim2025,wang2026c}.

Together, these systems make increasingly powerful capabilities available to mathematicians, but organizing them into an effective research process remains largely manual. Existing systems typically instantiate a particular procedure, for example an evolutionary search loop \citep{novikov2025c,lange2025b}, a team of planner, prover, and critic agents \citep{an2026,zhao2026,liu2026a,schmitt2026,he2026,cao2026a}, or a domain-specific research harness \citep{zhang2026e,kim2026}. By contrast, frontier mathematical research often requires systems to be combined or modified for the problem at hand, rather than used unchanged. \citet{georgiev2025c}, for example, manually connected AlphaEvolve, Gemini Deep Think, and AlphaProof so that a discovered construction was proved correct and then formally verified. However, such procedures are difficult to optimize through repeated scored execution, as in workflow and harness search \citep{zhang2025f,lee2026a}, since a single attempt can take hours or days and the decisive signal often arrives only once a construction is checked or a proof verified.

We introduce \textsc{Zero}, a framework for constructing such procedures as explicit, executable programs for the problem at hand. A workflow specifies how agents, deterministic computation, researcher decisions, and complete external research systems interact. A meta-agent constructs and modifies workflows, while a separate runtime executes them and maintains their state, including long-running interactive agent sessions and points where the researcher decides. The meta-agent can draw on prior research cases, reusable workflows, and external systems, but the resulting workflow is explicit and can be inspected and edited. This separates the research procedure from the particular systems used to carry it out. The programmable object in \textsc{Zero} is therefore the procedure itself, rather than a fixed mathematical agent, model, or harness. A workflow can be constructed from a problem, instantiated from researcher guidance, or derived by exposing and modifying the stages of an existing research system.

\begin{figure}[t]
  \centering
  \includegraphics[width=\linewidth]{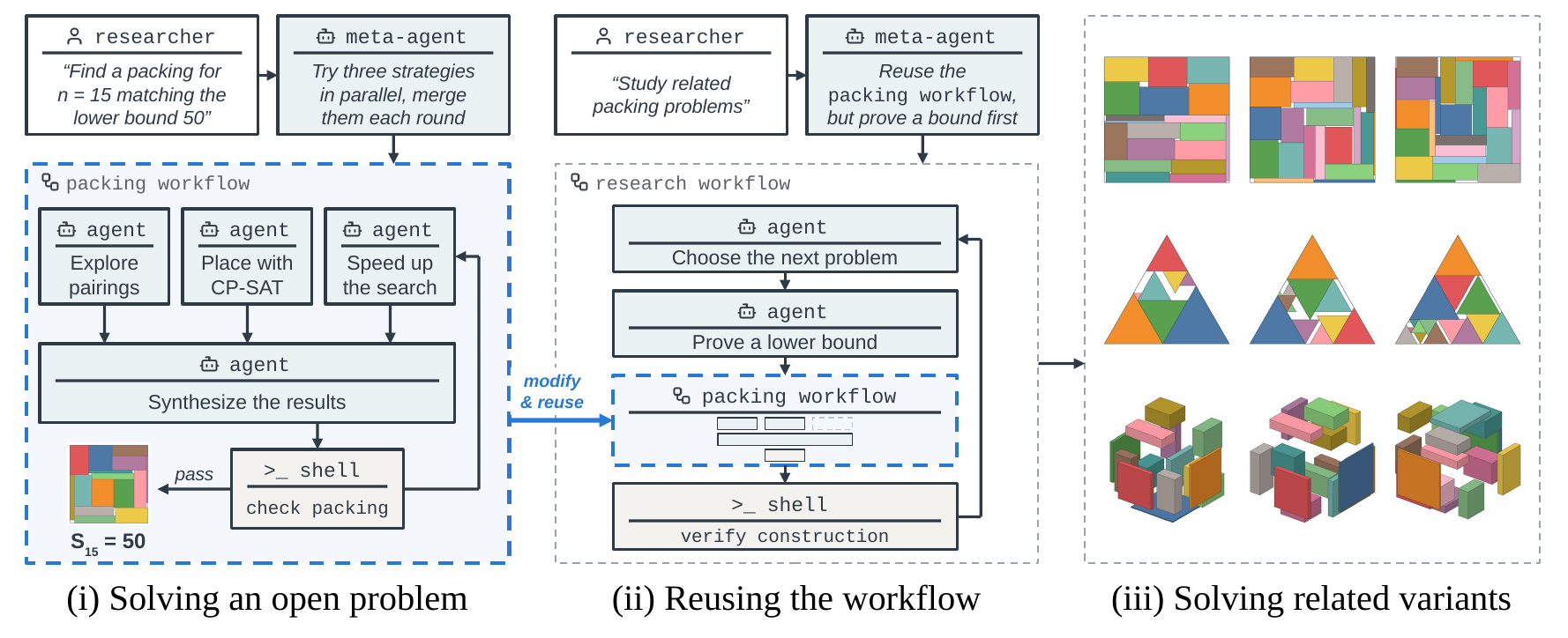}
  \caption{A workflow that solves one problem becomes a component for solving many.
(i)~The researcher states only the goal, a packing of 15 rectangles with side
lengths $1,\dots,30$ into a $50\times 50$ square (matching the area lower bound),
and provides existing search code. The meta-agent designs the
\texttt{packing workflow} itself, which finds such a packing and thereby solves
a case open for over twenty years.
(ii)~The researcher then outlines a research loop (choose a problem, prove a lower
bound, construct a packing) but does not specify which problems to study. The
meta-agent implements this loop as a \texttt{research workflow}, using a modified
\texttt{packing workflow} (blue) as its construction step.
(iii)~Packings found by the \texttt{research workflow} for rectangles, triangles,
and cuboids, many of which match their lower bound and are therefore optimal.}
  \label{fig:zero-architecture}
\end{figure}

Once represented as a workflow, a procedure can be revised at test time, reused on related problems, or modified locally. The representation also makes explicit the evidence produced at each stage, including numerical constructions, informal arguments, and formal proofs.

We evaluate \textsc{Zero} in four studies. In discrete rectangle packing, \textsc{Zero} constructs a search procedure that finds a \(50 \times 50\) packing for \(n=15\), matching the area lower bound and settling a case open for more than twenty years \citep{oeisA060655}; the procedure is then reused in a research workflow over related rectangle, cuboid, triangle, and tetrahedron packings. For Hadwiger--Nelson variants, \textsc{Zero} lowers the removed area of the best known planar almost-five-coloring from 3.74\% to 3.49\%, adapts the procedure to lower the removed volume of an almost-14-coloring of \(\mathbb{R}^3\) from 3.4622\% to 1.9851\%, and extends the known continuum of six-colorings from \([0.354, 0.657]\) to \([0.3064832, 0.6818709]\) \citep{mundinger2024,mundinger2025}. From a researcher-specified procedure, \textsc{Zero} constructs counterexamples answering two open questions of \citet{dey2025} on extensions of Geoffrion's theorem, with the arguments formalized in Lean. Finally, \textsc{Zero} augments two existing research harnesses, adding formal verification to VALG \citep{zhang2026e} and replacing AutoOPT's commercial solvers with an open stack \citep{kim2026}.

Our contributions are as follows.

\begin{enumerate}
  \item \textbf{We introduce \textsc{Zero}}, a framework for programming long-horizon mathematical research as executable workflows. At test time, a meta-agent builds and revises workflows for each research problem, while a stateful runtime executes them across interactive agents, mathematical tools, researcher decisions, and entire external research systems.
  \item \textbf{We validate \textsc{Zero} in four research-level studies.} It settles a rectangle-packing case open for over twenty years, answers two open questions on extensions of Geoffrion's theorem, improves Hadwiger--Nelson constructions, and extends existing mathematical research tools.
\end{enumerate}

\section{The \textsc{Zero} system}
\label{sec:methodology}

\textsc{Zero} represents a mathematical research procedure as an executable workflow. A workflow can assign a task and a set of tools to a subagent, execute a command, or invoke a complete research system such as AlphaEvolve \citep{novikov2025c}. Its control flow determines when these operations run and how their results shape subsequent work. A harness-agnostic runtime executes the workflow and maintains its current state in a persistent workspace.

The researcher interacts with \textsc{Zero} through a meta-agent, which is a general-purpose CLI coding agent configured with a \textsc{Zero}-specific system prompt and a set of skills. The meta-agent can construct and modify workflows, submit them for execution, and monitor their progress. The starting point depends on how far the researcher has already developed the research procedure. In mode (i), \emph{problem-led construction}, the project begins with a mathematical problem and relevant context but no prescribed procedure. The meta-agent decides how to organize the work and constructs the workflow. In mode (ii), \emph{researcher-directed construction}, the researcher describes how some or all of the research should proceed. The meta-agent turns this guidance into a complete workflow and fills in the remaining execution details. In mode (iii), \emph{system augmentation}, the researcher begins with an implemented mathematical research system. The meta-agent represents its procedure as a workflow so that individual parts can be modified, extended, or combined with other capabilities.

\Needspace{10cm}
\subsection[Executable research workflows]{Executable research workflows}
\label{sec:workflow-primitive}

\begin{wrapfigure}{r}{0.49\textwidth}
  \vspace{-0.8\baselineskip}
  \centering
  \resizebox{\linewidth}{!}{\input{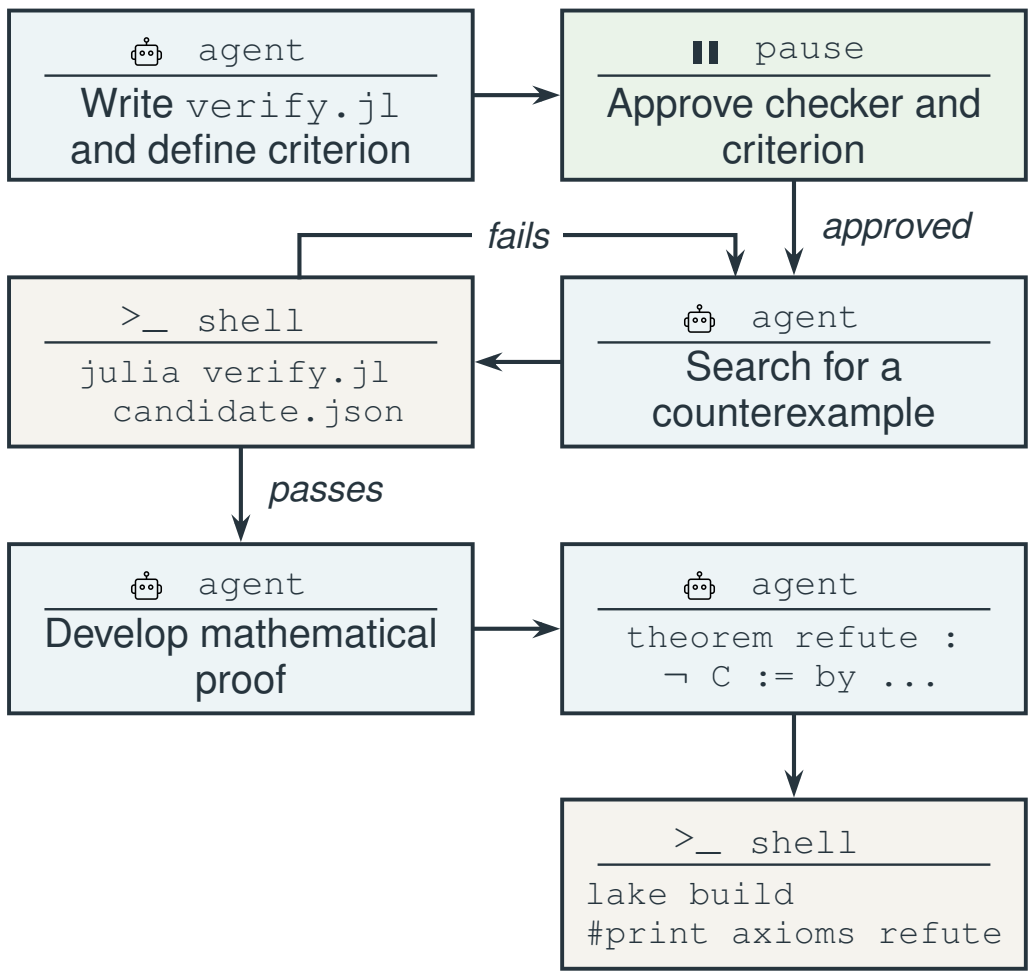}}
  \caption{Example workflow from the Lagrangian-relaxation study. Candidate counterexamples are tested by a preapproved checker, then proved mathematically and verified in Lean.}
  \label{fig:evidence-escalation}
  \vspace{-0.6\baselineskip}
\end{wrapfigure}

\textsc{Zero} represents a mathematical research workflow using three basic programming primitives.
An \texttt{agent} node starts an interactive CLI-agent session and assigns it a task.
Its configuration selects the CLI agent and provides native settings such as the model and available tools.
The node further specifies the working directory.
Agents primarily exchange work through the shared file system.
A node may end with an explicit structured handoff, but this is optional: otherwise, the harness-agnostic runtime derives the node outcome from the agent's final state.
While it runs, researchers and other agents can steer it by sending additional messages.
A \texttt{shell} node executes a command, ranging from a small mathematical check to a complete external research system.
A \texttt{pause} node waits for information or a decision from the researcher.
Workflows arrange these nodes in sequences, parallel branches, and bounded loops, and pass results and files between them.

A workflow records the stages of a research procedure and the checks connecting them. \Cref{fig:evidence-escalation} gives a simplified example based on the Lagrangian-relaxation study in \Cref{sec:geoffrion}. An agent first writes \texttt{verify.jl}, which numerically tests candidate counterexamples, and the researcher reviews the script and its acceptance criterion before search begins. Inside a loop, another agent proposes candidates and the same script checks each one. If the test passes, this provides computational evidence, but does not establish that the counterexample is correct. The workflow therefore sends passing candidates to further stages that develop a mathematical proof, formalize it in Lean, and finally build the development and inspect its axioms.

\subsection{Constructing and running workflows}
\label{sec:meta-agent}

The meta-agent is a CLI coding agent and the researcher's interface to \textsc{Zero}. It is separate from the \texttt{agent} nodes introduced above. The meta-agent writes and edits workflows, submits them to the runtime, and monitors their execution. Its system prompt specifies this role. When a skill is invoked, the meta-agent reads its instructions and gains access to any accompanying tools or templates.

\textsc{Zero} provides one skill for each starting point. \texttt{/design-workflow} starts from a mathematical objective, its context, and the available artifacts, leaving the meta-agent to choose the research procedure. \texttt{/implement-workflow} starts from a partial or complete procedure and translates it into the primitives from \Cref{sec:workflow-primitive}. \texttt{/augment-system} starts from an existing research system and a requested change. The meta-agent maps the relevant stages to workflow nodes and modifies them there. The researcher can invoke a skill directly, or leave the choice to the meta-agent.

Before launch, the runtime checks the workflow and its inputs. This check covers node definitions, input schemas, launch profiles, conditions, and loop bounds without executing any nodes. Once it passes, the runtime records the execution plan and starts nodes as their dependencies complete. The researcher can answer \texttt{pause} nodes or message running agents. \textsc{Zero} does not rewrite the workflow while it is executing. Adaptation occurs at two levels: agents may change how they pursue their assigned tasks within a run, while the meta-agent can use completed outputs and failures to revise the workflow for a subsequent run. Appendix~\ref{app:firstproof-workflows} gives the complete JSON for a minimal bounded prover--verifier loop.

\subsection{Finding and incorporating research systems}
\label{sec:resource-evidence}
\label{sec:cep}

\textsc{Zero} uses \texttt{source-observatory} to find relevant case
studies and research systems in papers and GitHub repositories. Our
snapshot contains 735 mathematical case studies extracted from 230
papers, together with 207 candidate repositories from a separate GitHub
search (Appendix~\ref{app:framework-state}). For a new task, BM25
retrieves related case studies. Executable procedures are kept separately
in the workflow library.

When a system appears useful, the meta-agent can add its code, wrap a
pinned implementation, or connect to a hosted interface. It can treat
the system as a single workflow step or expose its internal stages when
they need to be modified or combined. Section~\ref{sec:openevolve-representation}
illustrates this representation process with OpenEvolve. Appendix~\ref{app:firstproof-workflows}
documents representations of the three FirstProof Batch~2 multi-agent
submissions \citep{abouzaid2026b}.
\label{sec:firstproof-workflows}

\section{Experiments and case studies}
\label{sec:experiments-case-studies}

We evaluate \textsc{Zero} across four studies that exercise different ways of
programming mathematical research. Packing and coloring test workflow
construction, reuse, and adaptation
(\cref{sec:rectangle-packing,sec:hadwiger-nelson}). Lagrangian relaxation
starts from a researcher-specified procedure that \textsc{Zero} turns into an
executable workflow (\cref{sec:geoffrion}). The final studies begin from
existing research systems and test whether their procedures can be represented,
modified, and extended as workflows (\cref{sec:harness-augmentation}).
Appendix~\ref{app:experimental-setup} summarizes the starting points, system
roles, human review, and validation for each study.

\subsection{Rectangle packing}
\label{sec:rectangle-packing}

Packing problems are common testbeds for AI-assisted discovery \citep{novikov2025c,lange2025b,wang2025a}.
We study a discrete variant in which $n$ rectangles with $2n$ distinct integer side lengths must be packed, axis-aligned and without overlap, into the smallest square of side $S_n$.
A solution specifies both the \emph{pairing} of side lengths and the positions.
The following lower bound holds:
\[
    S_n \geq \left\lceil \sqrt{n(n+1)(2n+1)/3}\, \right\rceil,
\]
For $n=15$, this lower bound equals $50$.
The case $n=15$ remained the only unresolved value among $n\leq 17$ for over 20 years \citep{oeisA060655}.
Since this lower bound is $50$, any packing in a $50\times50$ square proves optimality.

\begin{figure}[!t]
  \centering
  \setlength{\tabcolsep}{1pt}
  \newlength{\packingcellsize}
  \newlength{\packingimagesize}
  \setlength{\packingcellsize}{0.155\linewidth}
  \setlength{\packingimagesize}{0.15\linewidth}
  \newcommand{\packingthumb}[1]{%
    \begin{minipage}[c][\packingcellsize][c]{\packingcellsize}%
      \centering
      \includegraphics[width=\packingimagesize,height=\packingimagesize,keepaspectratio]{#1}%
    \end{minipage}%
  }

  \begin{minipage}[t]{0.325\linewidth}
    \centering
    \begin{tabular}{@{}cc@{}}
      \packingthumb{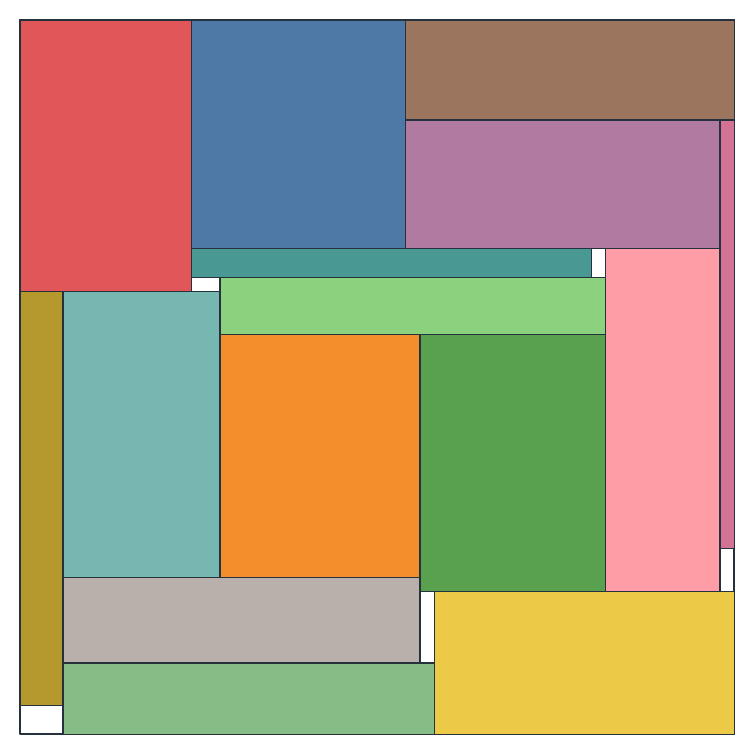} &
      \packingthumb{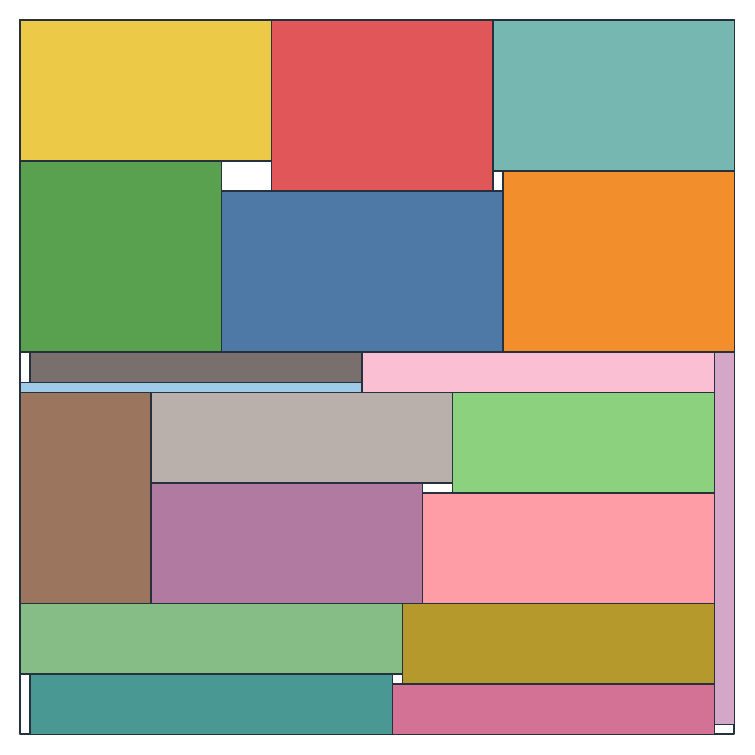} \\
      \packingthumb{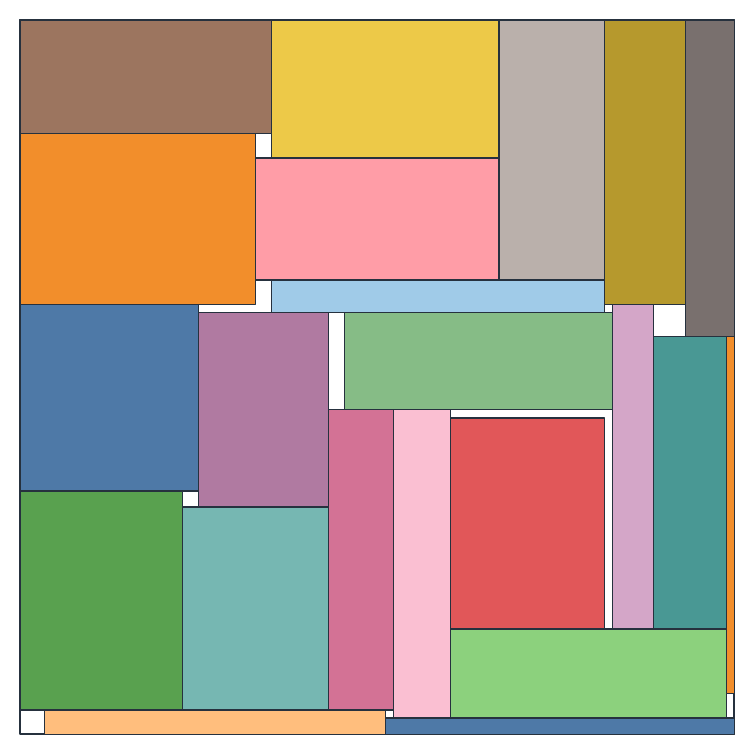} &
      \packingthumb{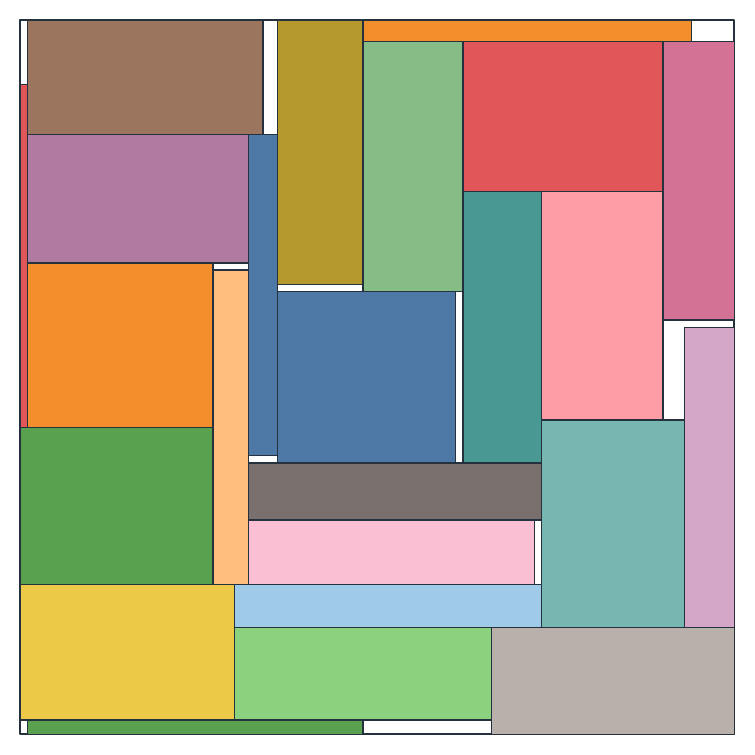}
    \end{tabular}
  \end{minipage}\hfill
  \begin{minipage}[t]{0.325\linewidth}
    \centering
    \begin{tabular}{@{}cc@{}}
      \packingthumb{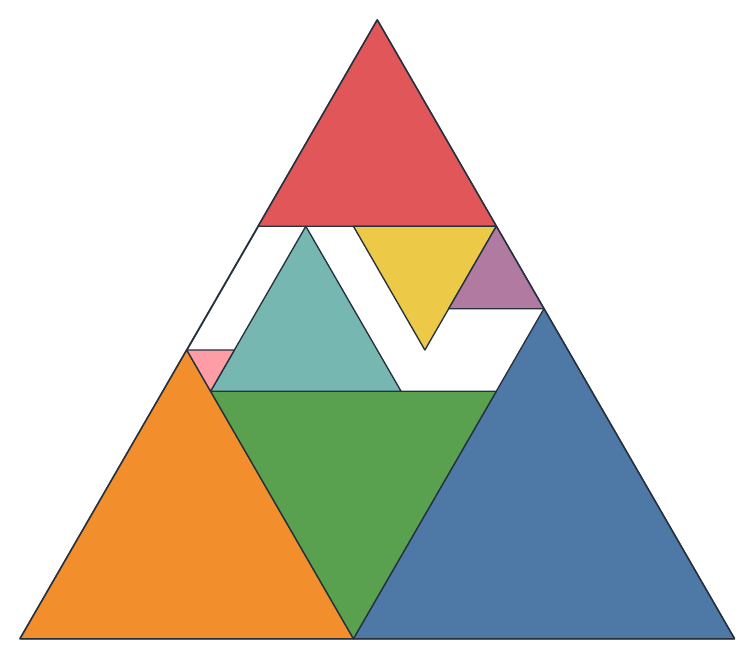} &
      \packingthumb{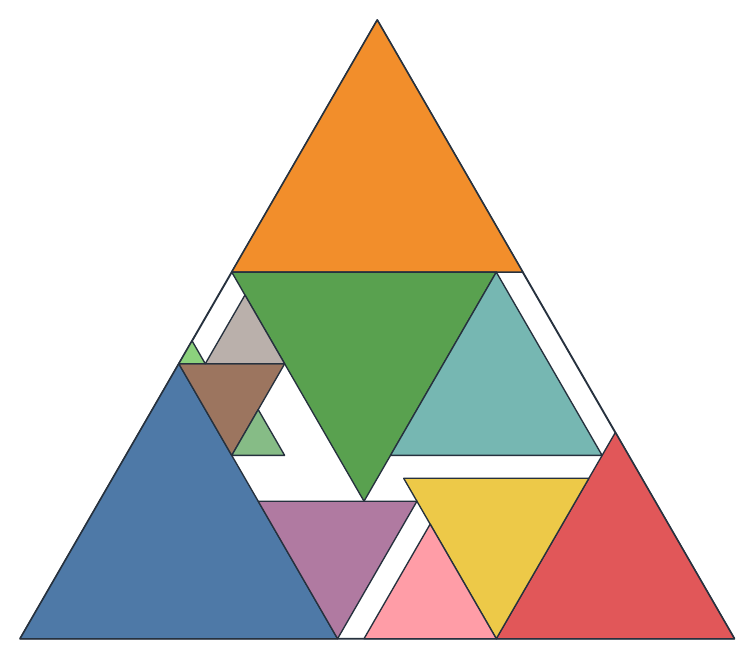} \\
      \packingthumb{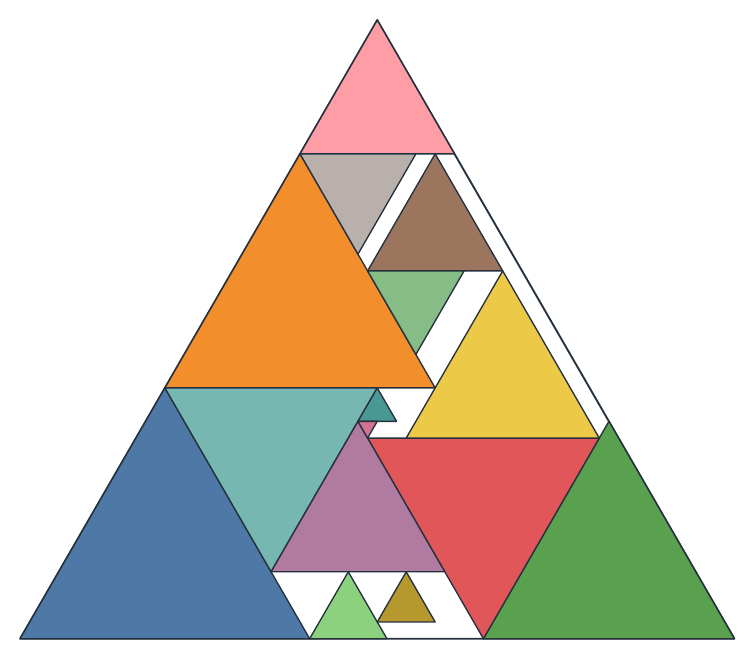} &
      \packingthumb{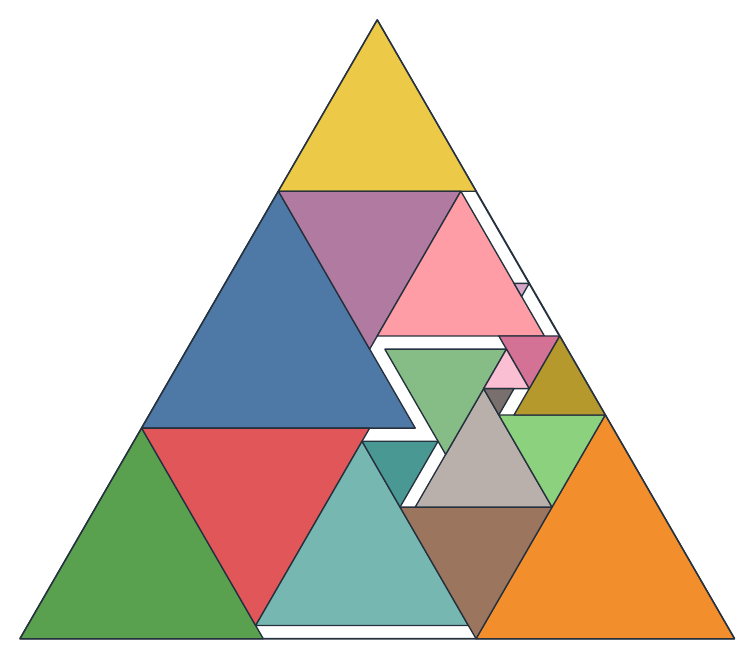}
    \end{tabular}
  \end{minipage}\hfill
  \begin{minipage}[t]{0.325\linewidth}
    \centering
    \begin{tabular}{@{}cc@{}}
      \packingthumb{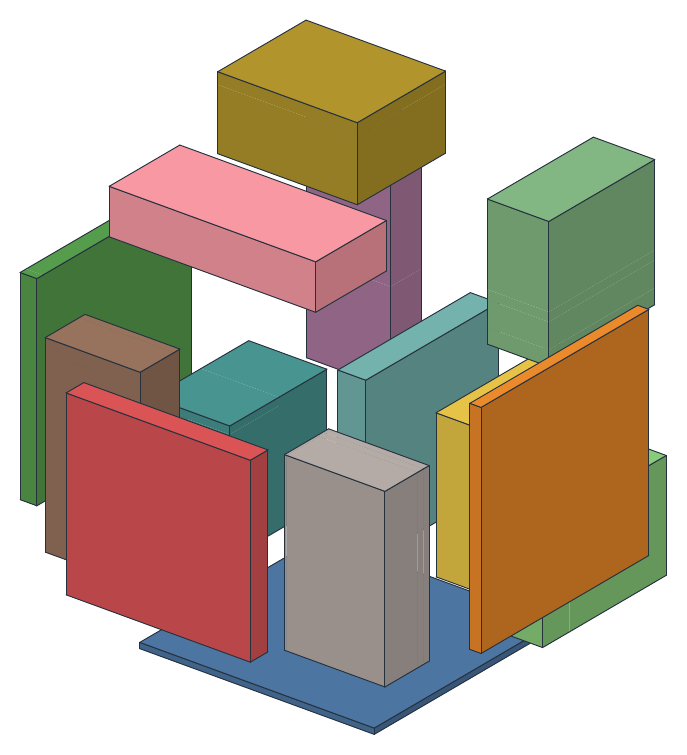} &
      \packingthumb{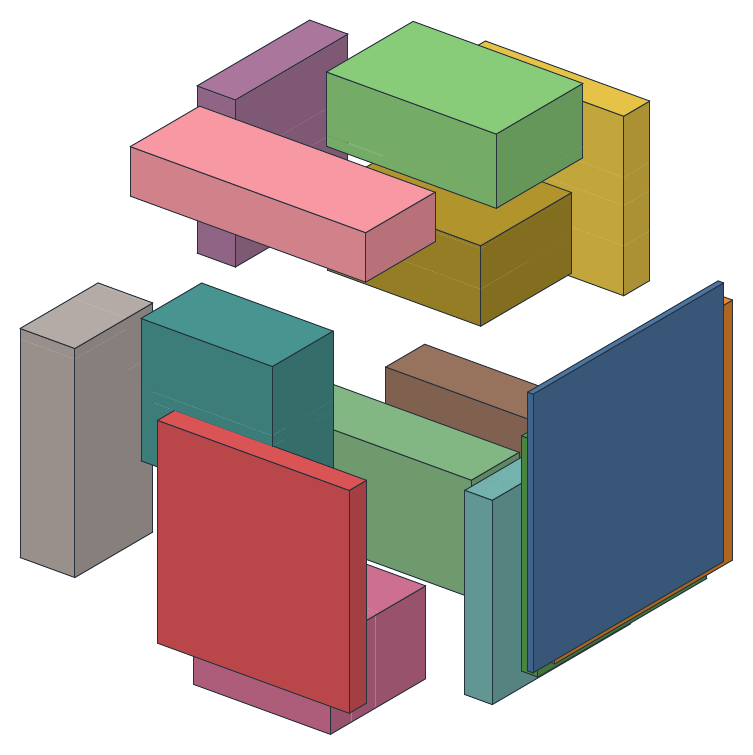} \\
      \packingthumb{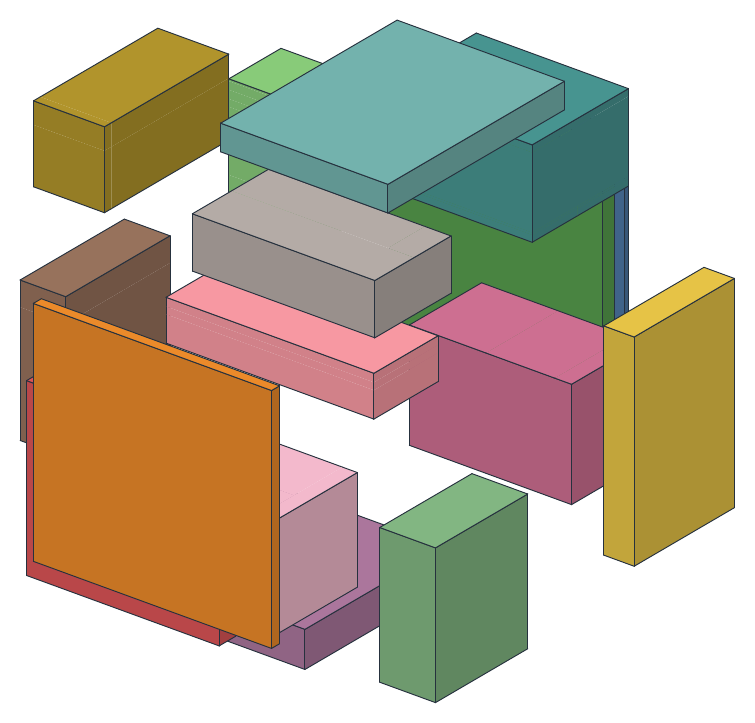} &
      \packingthumb{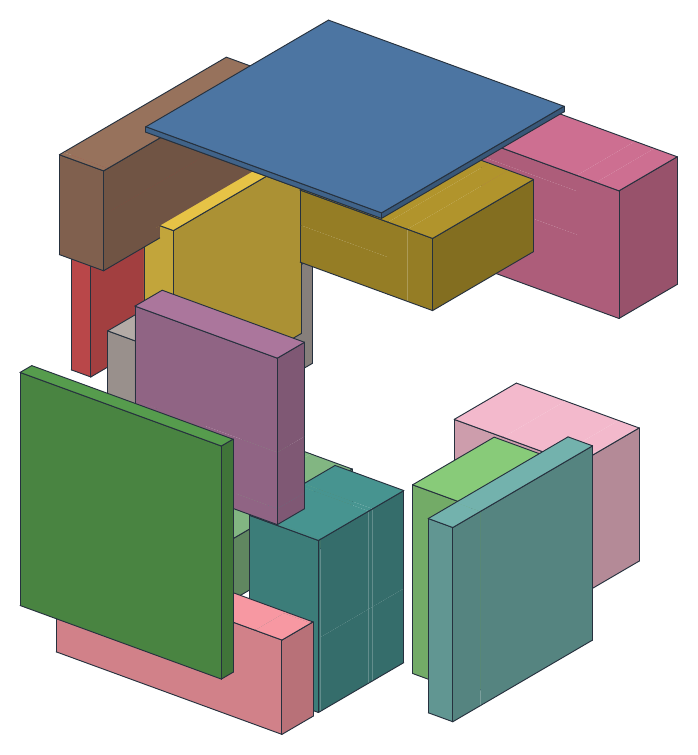}
    \end{tabular}
  \end{minipage}

  \caption{Selected packings produced in the discrete-packing study. From left to right, the panels show axis-aligned rectangles in a square, equilateral triangles in an equilateral triangle, and axis-aligned cuboids in a cube. The three-dimensional views are exploded to make the individual pieces visible.}
  \label{fig:rectangle-packing-gallery}
\end{figure}

\Needspace{10cm}
\subsubsection{Resolving $n=15$}
\begin{wraptable}{r}{0.48\textwidth}
\centering
\small
\setlength{\tabcolsep}{3pt}
\renewcommand{\arraystretch}{0.92}
\begin{tabular}{@{}lrr@{}}
\toprule
Method & Tokens & Best $S$ \\
\midrule
CP-SAT             & n/a  & n/f \\
SCIP               & n/a  & n/f \\
\addlinespace[1pt]
Best-of-16 agents  & 22M  & 51 \\
ShinkaEvolve       & 23M  & 51 \\
Agentic Researcher & 257M & 51 \\
\addlinespace[1pt]
\textsc{Zero}      & 21M & \textbf{50} \\
\bottomrule
\end{tabular}
\caption{%
Search for $S_{15}=50$.
All methods ran for 24 hours.
Token counts include cache reads and are rounded to the nearest million.
The n/a entries denote solver-only runs.
The n/f entries indicate that no packing was found.}
\label{tab:rectangle-packing-baselines}
\vspace{-0.6\baselineskip}
\end{wraptable}
We used problem-led mode, invoking \texttt{/design-workflow} with the objective and an existing Java search code.
We used GPT~5.5 for this experiment.
\textsc{Zero} built a multi-round workflow with a solver agent tuning direct formulations, an efficiency agent porting the search to Rust, a free exploration agent, and a synthesis agent combining their results after each round.
The exploration agent enumerated promising pairings, and the solver agent passed them to CP-SAT as fixed input to the placement problem.
This produced a packing with side $50$, proving $S_{15}=50$ (Appendix~\ref{app:rectangle-packing}).
We chose baselines to test whether direct optimization, parallel sampling, iterative program improvement, or a larger autonomous-research budget was sufficient.
CP-SAT and SCIP jointly optimized pairings and placements on 32 CPU cores, each with a 24-hour wall-clock budget.
Best-of-16 ran 16 independent Pi coding-agent searches \citep{earendilworks_pi}, testing inference-time scaling without cross-run synthesis.
ShinkaEvolve \citep{lange2025b} tested evolutionary program improvement, while Agentic Researcher \citep{zimmer2026} tested long-horizon autonomous research at a substantially larger token budget.
None found a packing with side $50$ (Table~\ref{tab:rectangle-packing-baselines}).

\subsubsection{From solving a problem to programming research}
In our second packing experiment, we tested whether the $n=15$ methodology could seed a research program for discovering and solving related packing problems.
We did not specify in advance which packing problems to study, that is, the number of objects, their dimension, or their shape, nor what lower bounds to seek.
Using \texttt{/implement-workflow}, we asked \textsc{Zero} to construct a workflow in which an outer agent selected the next problem based on the results so far, prioritizing experiments expected to be informative.
For each problem, an inner agent proposed and attempted to prove a lower bound, which gave the construction agent a concrete target.
The construction agent applied the $n=15$ methodology or adapted it to the new geometry.
Proved bounds and verified constructions then informed the outer agent's next choice.

For rectangles with $18\leq n\leq24$, the workflow found optimal packings in three cases and packings within $1$ of the lower bound in the other four; Appendix~\ref{app:packing-construction-inventory} gives every resulting construction.
It then extended the program to three-dimensional cuboids, equilateral triangles, and tetrahedra.
For the latter two, side lengths were fixed rather than paired, so the construction agent fixed the largest shape and solved the remaining placement with CP-SAT (\Cref{fig:rectangle-packing-gallery}).
To the best of our knowledge, these constructions have not previously appeared in the literature.

\WFclear

\subsection{Improving Hadwiger--Nelson constructions}
\label{sec:hadwiger-nelson}

The Hadwiger--Nelson problem asks for the minimum number of colors needed to color the Euclidean plane so that points at unit distance receive different colors.
More than seventy years after it was posed, the answer remains known only to lie between five and seven.
We study two families of related construction problems.
See \cref{app:hadwiger-nelson} for precise definitions and historical context.
We used GPT~6 Astra for the Hadwiger--Nelson experiments.

\begin{figure}[!b]
  \centering
  \renewcommand{\thesubfigure}{\roman{subfigure}}
  \begin{subfigure}[t]{0.32\linewidth}
    \centering
    \includegraphics[width=\linewidth]{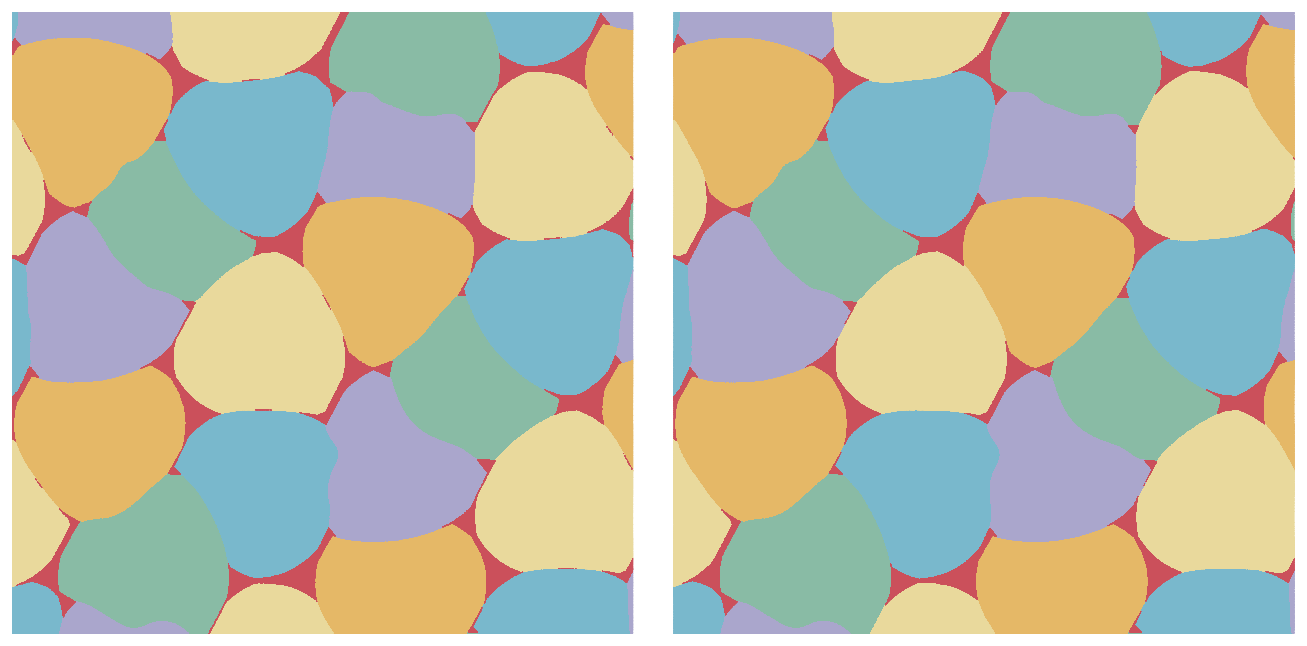}
    \caption{Planar almost-five}
    \label{fig:coloring-comparison-5}
  \end{subfigure}\hfill
  \begin{subfigure}[t]{0.32\linewidth}
    \centering
    \includegraphics[width=\linewidth]{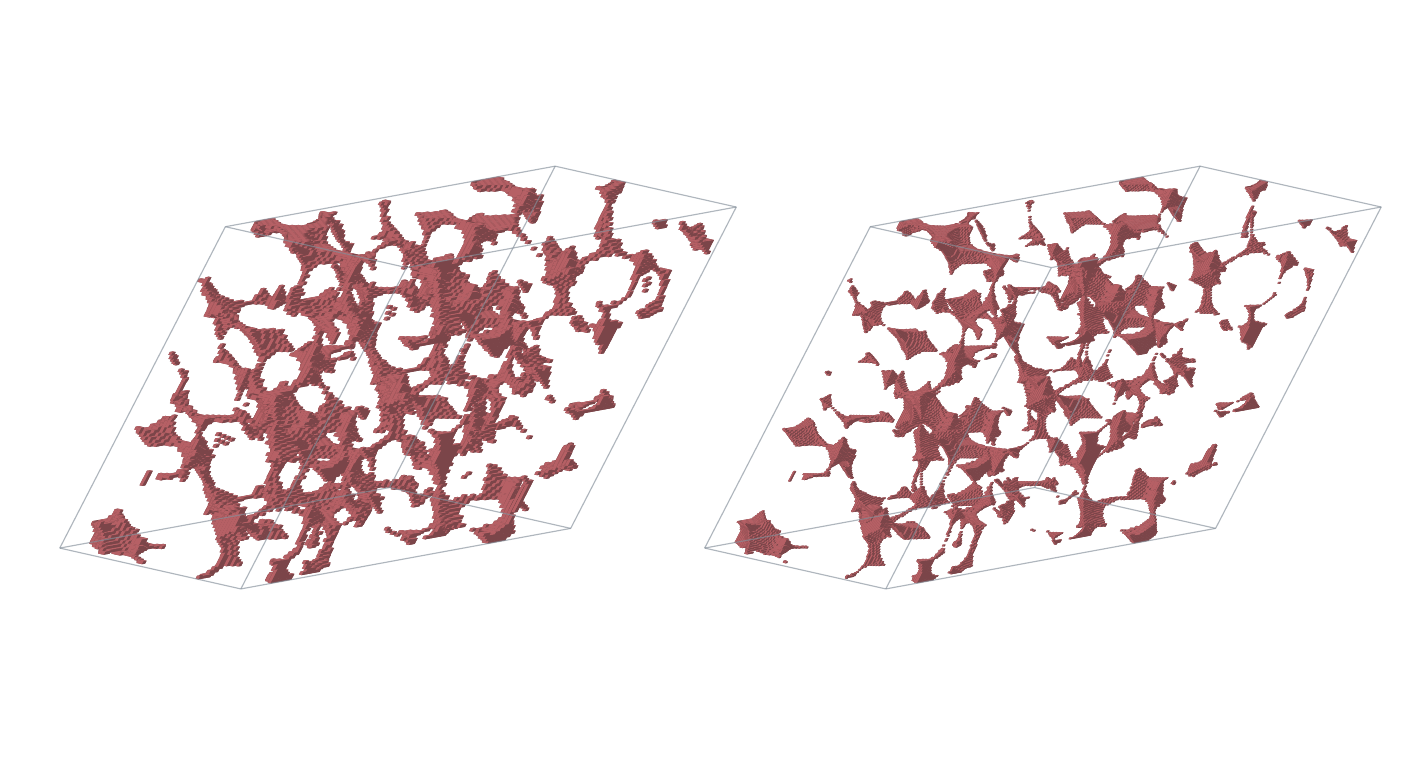}
    \caption{3D almost-14}
    \label{fig:coloring-comparison-3d}
  \end{subfigure}\hfill
  \begin{subfigure}[t]{0.32\linewidth}
    \centering
    \includegraphics[width=\linewidth]{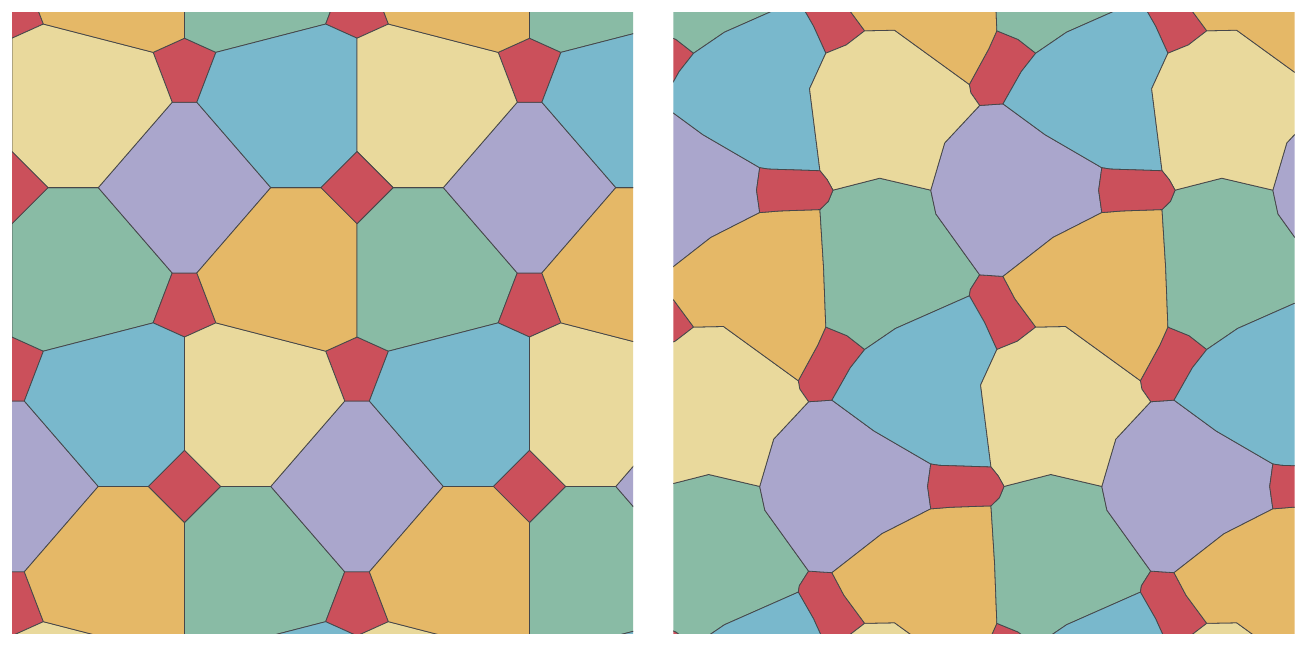}
    \caption{Off-diagonal six}
    \label{fig:coloring-comparison-offdiagonal}
  \end{subfigure}
  \caption{Three variants of the Hadwiger--Nelson problem. Each pair compares a published construction \citep{mundinger2024,mundinger2025} (left panel) with our construction (right panel). (i) Almost-five-coloring of the plane, with a significant reduction in the removed area. (ii) Almost-14-coloring of $\mathbb{R}^3$, with a visibly smaller removed region. (iii) Off-diagonal six-coloring of the plane, where our search finds a more complex periodic pattern.}
  \label{fig:coloring-comparisons}
\end{figure}

\subsubsection{Almost-colorings}
An \emph{almost-$k$-coloring} leaves part of the space uncolored while requiring every colored class to avoid unit distance.
The objective is to minimize the fraction of area or volume left uncolored.
We consider an almost-five-coloring of the plane (\cref{fig:coloring-comparison-5}) and an almost-14-coloring of $\mathbb{R}^3$ (\cref{fig:coloring-comparison-3d}).
Using a neural approach, \citet{mundinger2025} reduced the removed fraction in the planar problem from $4.01\%$ to $3.74\%$ and constructed a three-dimensional almost-14-coloring with removed fraction $3.4622\%$.

We used \texttt{/design-workflow} with only the planar almost-five-coloring objective.
\textsc{Zero} designed a workflow in which an agent gathered the relevant context and files for GPT Pro, whose guidance informed three approaches pursued by independent agents.
The successful approach combined refinement of a periodic coloring, local recoloring, and integer optimization to recover removed area, with separately implemented exact geometric checks validating the construction.
It reduced the removed area from $3.74\%$ to $3.49\%$.
For comparison, both a coding agent working directly in the CLI and a domain expert using GPT~6 Astra inside Codex obtained $3.57\%$.
We then supplied the successful procedure through \texttt{/implement-workflow} and adapted both the refinement method and the geometric checks to almost-14-coloring in three dimensions.
The resulting construction reduced the removed volume from $3.4622\%$ to $1.9851\%$, a relative reduction of $42.7\%$.

\subsubsection{Extending the continuum of six-colorings}
An \emph{off-diagonal six-coloring} colors the whole plane with five colors that avoid unit distance and a sixth color that avoids a distance $d>0$ (\cref{fig:coloring-comparison-offdiagonal}).
The objective is to extend the range of values of $d$ for which such a coloring is known.
\citet{mundinger2024} established $0.354 \leq d \leq 0.657$, the first extension of the known range in thirty years, using two overlapping constructions.
Their first construction varies with $d$ and covers $[0.354,0.553]$, while their second is a single fixed coloring valid throughout $[0.418,0.657]$.
Together, the two intervals certify the full continuum between their outer endpoints.

\begin{figure}[!t]
  \centering
  \newlength{\offdiagcellwidth}
  \newlength{\offdiagcellheight}
  \setlength{\offdiagcellwidth}{0.19\linewidth}
  \setlength{\offdiagcellheight}{0.18\linewidth}
  \newcommand{\offdiagthumb}[1]{%
    \begin{minipage}[c][\offdiagcellheight][c]{\offdiagcellwidth}%
      \centering
      \includegraphics[width=\offdiagcellwidth,height=\offdiagcellheight,keepaspectratio]{#1}%
    \end{minipage}%
  }
  \offdiagthumb{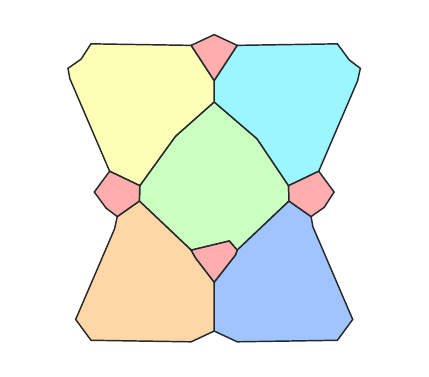}\hfill
  \offdiagthumb{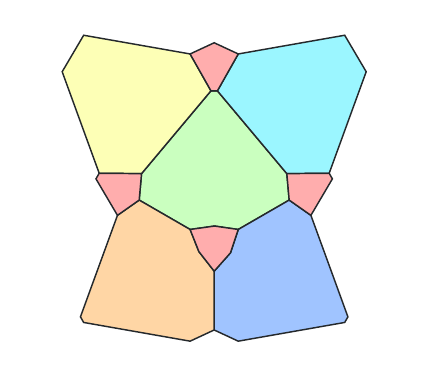}\hfill
  \offdiagthumb{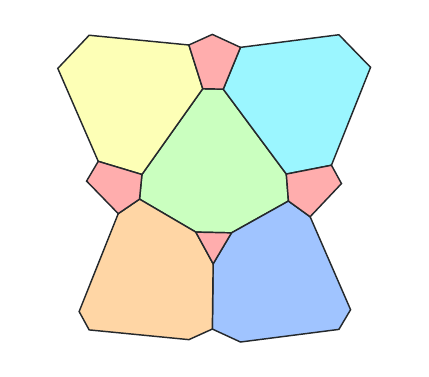}\hfill
  \offdiagthumb{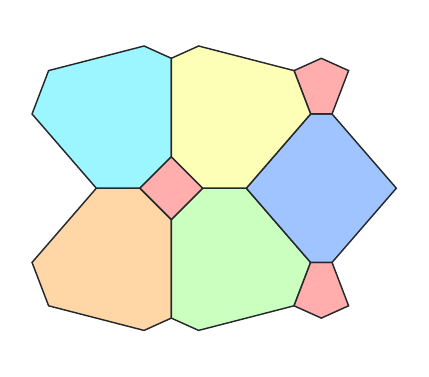}\hfill
  \offdiagthumb{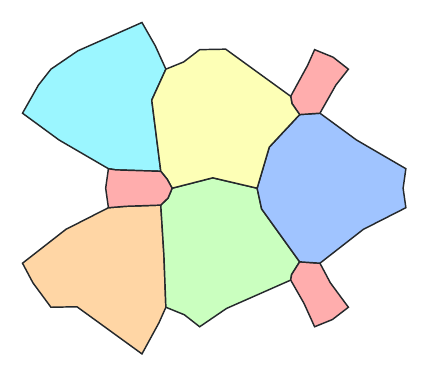}
  \caption{Five fixed periodic six-colorings whose certified intervals overlap to cover $[0.3064832,0.6818709]$. Each panel is a complete repeat block for a different interval, and consecutive intervals overlap so that their union certifies the full range.}
  \label{fig:offdiagonal-fixed-blocks}
\end{figure}

This experiment therefore required a family of constructions rather than a single improved coloring.
We used \texttt{/implement-workflow} to construct an iterative workflow around the current set of certified intervals.
An outer agent first decided whether the next attempt should lower the left endpoint, raise the right endpoint, or fill a gap between existing intervals.
An inner construction agent then searched for an off-diagonal six-coloring addressing that target.
A separate verifier agent attempted to prove that the proposed coloring avoids the required distances throughout its claimed interval, following the geometric verification strategy of \citet{mundinger2024}.
Only a verified interval was added to the certified union, after which the outer agent selected the next target and the process repeated.
The workflow produced five fixed periodic colorings whose overlapping intervals jointly certify $0.3064832 \leq d \leq 0.6818709$, extending both endpoints of the continuum established by \citet{mundinger2024} (\cref{fig:offdiagonal-fixed-blocks}).

\subsection{Resolving open questions on Lagrangian relaxation}
\label{sec:geoffrion}

Lagrangian relaxation is a standard way to bound an integer program without solving it directly.
Given an integer set $X\subseteq\mathbb Z^n$, objective $c^\top x$, and constraints $Ax\geq b$, two natural bounds are
\[
v^L=\sup_{\lambda\geq0}\inf_{x\in X}
\left(c^\top x+\lambda^\top(b-Ax)\right),
\qquad
\bar v^\star=\inf\left\{c^\top x\mid Ax\geq b,\ x\in\overline{\operatorname{conv}}(X)\right\}.
\]
The first is the best bound obtained by moving the constraints into the objective, while the second replaces the discrete set $X$ by its closed convex hull.
Geoffrion's theorem identifies settings in which they coincide, that is, $v^L=\bar v^\star$.

\citet{dey2025} extended this equality and asked whether it still holds when the closed convex hull is locally polyhedral but the finite optimum $\bar v^\star$ is not attained, and whether a result for one rational constraint extends to multiple rational constraints.
A counterexample to either extension requires $v^L<\bar v^\star$.

We used these questions to evaluate researcher-directed workflow construction.
We specified a procedure that searched for a counterexample using a numerical checker, proved and independently verified any accepted candidate, and then formalized the proof in Lean.
If the search exhausted its budget, the procedure instead attempted to prove and formalize the proposed extension.
\textsc{Zero} converted these instructions into the executable workflow shown in \cref{fig:evidence-escalation} and assigned its stages to agents and tools.

For both questions, the counterexample branch succeeded.
For the nonattainment question, the workflow constructed $X\subseteq\mathbb Z^4$ with $v^L=-1<0=\bar v^\star$, where the closed convex hull is locally polyhedral and the latter infimum is not attained.
For the multiple-constraint question, it constructed an example with $v^L=0<1=\bar v^\star$ using the integer points of a closed, non-polyhedral convex set in $\mathbb R^4$.
A subsequent run strengthened this result to $X=Q\cap\mathbb Z^5$, where $Q$ is a polyhedron defined by seven linear inequalities.
These counterexamples answer both open questions negatively.

The same workflow formalized the accepted arguments using GPT~5.6 Sol in Pi and Aristotle.
It produced three Lean developments that compiled without admissions and passed the axiom and statement-preservation checks.
The complete constructions and proofs appear in \cref{app:geoffrion-counterexamples}.

Finally, the workflow generated a standalone paper modeled on \citet{dey2025}.
The results were correct, but the exposition required human revision and did not consistently reach publication quality.

\subsection{Representing and extending existing research systems}
\label{sec:harness-augmentation}

We first show how \textsc{Zero} represents the internal procedures of an existing research system in editable form. We then test whether such representations can be extended with new capabilities.

\subsubsection{Representing and modifying evolutionary search}
\label{sec:openevolve-representation}

\begin{wrapfigure}{r}{0.33\textwidth}
\centering
\begin{tikzpicture}[
  x=1cm,y=1cm,
  wire/.style={draw=ink,line width=.58pt,line cap=rect,line join=miter},
  arrow/.style={wire,-{Stealth[length=1.35mm,width=.9mm]}},
  agentbox/.style={draw=ink,fill=agentfill,line width=.55pt,minimum width=1.20cm,minimum height=.72cm,inner sep=0pt},
  shellbox/.style={draw=ink,fill=shellfill,line width=.55pt,minimum width=1.20cm,minimum height=.72cm,inner sep=0pt},
  typeLabel/.style={font=\ttfamily\fontsize{5.0}{5.5}\selectfont,text=ink,anchor=west},
  body/.style={font=\sffamily\fontsize{6.2}{6.8}\selectfont,text=ink,align=center}
]
\definecolor{ink}{HTML}{26343D}
\definecolor{agentfill}{HTML}{EDF4F6}
\definecolor{shellfill}{HTML}{F5F3EE}

\node[shellbox] (select) at (-1.40,0) {};
\node[font=\ttfamily\fontsize{5.4}{5.8}\selectfont,text=ink] at (-1.67,.18) {\textgreater\_};
\node[typeLabel] at (-1.55,.18) {shell};
\draw[wire,line width=.34pt] (-1.92,.08)--(-.88,.08);
\node[body] at (-1.40,-.15) {select};

\node[agentbox] (mutate) at (0,0) {};
\node[inner sep=0pt] at (-.31,.18) {\includegraphics[width=.16cm]{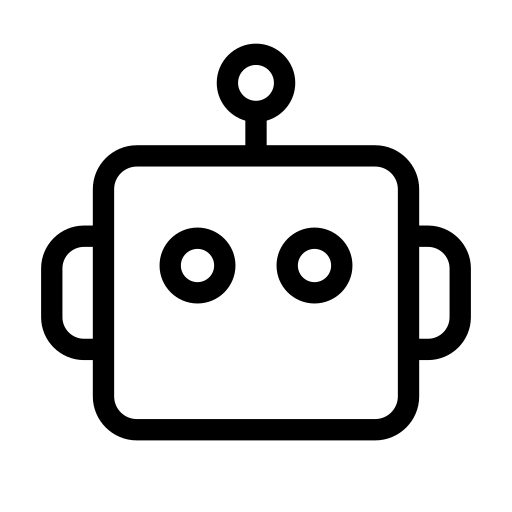}};
\node[typeLabel] at (-.19,.18) {agent};
\draw[wire,line width=.34pt] (-.52,.08)--(.52,.08);
\node[body] at (0,-.15) {mutate};

\node[shellbox] (evaluate) at (1.40,0) {};
\node[font=\ttfamily\fontsize{5.4}{5.8}\selectfont,text=ink] at (1.13,.18) {\textgreater\_};
\node[typeLabel] at (1.25,.18) {shell};
\draw[wire,line width=.34pt] (.88,.08)--(1.92,.08);
\node[body] at (1.40,-.15) {evaluate};

\draw[arrow] (select.east)--(mutate.west);
\draw[arrow] (mutate.east)--(evaluate.west);
\draw[arrow] (evaluate.south)--++(0,-.28)-|(select.south);

\node[agentbox,dashed] (select-agent) at (-1.40,-1.35) {};
\node[inner sep=0pt] at (-1.71,-1.17) {\includegraphics[width=.16cm]{figures/assets/bot.png}};
\node[typeLabel] at (-1.59,-1.17) {agent};
\draw[wire,dashed,line width=.34pt] (-1.92,-1.27)--(-.88,-1.27);
\node[body] at (-1.40,-1.50) {select};

\node[agentbox] (mutate-agent) at (0,-1.35) {};
\node[inner sep=0pt] at (-.31,-1.17) {\includegraphics[width=.16cm]{figures/assets/bot.png}};
\node[typeLabel] at (-.19,-1.17) {agent};
\draw[wire,line width=.34pt] (-.52,-1.27)--(.52,-1.27);
\node[body] at (0,-1.50) {mutate};

\node[shellbox] (evaluate-agent) at (1.40,-1.35) {};
\node[font=\ttfamily\fontsize{5.4}{5.8}\selectfont,text=ink] at (1.13,-1.17) {\textgreater\_};
\node[typeLabel] at (1.25,-1.17) {shell};
\draw[wire,line width=.34pt] (.88,-1.27)--(1.92,-1.27);
\node[body] at (1.40,-1.50) {evaluate};

\draw[arrow] (select-agent.east)--(mutate-agent.west);
\draw[arrow] (mutate-agent.east)--(evaluate-agent.west);
\draw[arrow] (evaluate-agent.south)--++(0,-.28)-|(select-agent.south);
\end{tikzpicture}
\captionsetup{font=small,justification=raggedright,singlelinecheck=false}
\caption{OpenEvolve (top) and an extension that replaces selection with an agent choosing the program to modify (bottom).}
\label{fig:openevolve-workflow}
\vspace{-0.8em}
\end{wrapfigure}

We use OpenEvolve to illustrate how \textsc{Zero} can represent an existing research system in a form that remains editable.
Calling the complete implementation through a single opaque shell node does not meet this criterion.
Our representation uses shell nodes for selection, evaluation, and archive updates, while an agent node performs LLM-based mutation (Figure~\ref{fig:openevolve-workflow}).
This decomposition makes modifications local.
The lower workflow replaces the selection shell node with an agent that chooses which archived program to modify, while retaining the same mutation, evaluation, and archive components.
The exposed components can also be extended with task-specific validation or composed with other workflows.
Appendix~\ref{app:firstproof-workflows} describes additional representations of prover--verifier loops and the ProofCouncil, Moonshot, and Momus systems from FirstProof.

We use \texttt{/augment-system} to test whether two skill-based systems, VALG and AutoOPT, can be translated into workflows and extended with a missing capability.
The resulting workflows separate agentic reasoning from deterministic computation and validation.

\subsubsection{VALG: adding formal verification}

VALG guides machine-learning theory research from problem formulation to candidate proofs \citep{zhang2026e}.
Its 22 reported theorem candidates received LLM review and a limited human audit, leaving formal verification as an explicit gap.
We added a \textsc{Zero} workflow in which agents planned and implemented the proof, while Lean compilation and statement checks provided deterministic validation.
The theorem estimates an unknown mean from one bit per independent observation, with every query fixed before the observations are seen \citep{lau2026interaction}.
For its measure-theoretic and concentration arguments, \textsc{Zero} retrieved AI4SLT, a Lean library for formal statistical learning theory, and pinned a compatible Lean 4.32 environment \citep{zhang2026ai4slt}.

The first complete development compiled, but source review identified a circular construction of an auxiliary probability law and four mismatches with the source statement.
Repair and integration stages corrected these defects and reran the checks.
The final 36-module, 7,853-line development formalizes the protocol, sample bound, and probability guarantee in all three moment regimes, compiles without admissions, and matches the source under human and GPT Pro review.
Appendix~\ref{app:valg-formal-validation} gives the formal target, repairs, verification records, and cost breakdown.

\subsubsection{AutoOPT: replacing commercial solvers}

AutoOPT combines numerical search for first-order methods with LLM-assisted derivation and Lean formalization \citep{kim2026}.
Its numerical stages depended on MOSEK and Gurobi, which prevented the harness from running with an entirely open solver stack.
We translated the fixed-method, local-design, and global-search stages into deterministic workflow nodes and replaced their backends with Clarabel, Ipopt, and SCIP.

Clarabel reproduced the fixed-method programs, and Ipopt recovered the local designs.
A direct SCIP translation found candidate methods but produced weak lower bounds because it did not enforce the positive-semidefinite slack effectively.
We therefore ported the two-pass BnB-PEP procedure and added a SCIP constraint handler that separates violated positive-semidefinite constraints.
The resulting workflow recovered the published ITEM-f and lemniscate results.
Its global runs reached the reported $1\%$ tolerance for $N=1,\ldots,5$, with the source's support restrictions retained for $N=3,4,5$.
Independent primal and dual PEPs checked the recovered methods.
Appendix~\ref{app:autoopt-open-backend} gives the numerical comparisons and implementation details.

\section{Related work}
\label{sec:related-work}

\textbf{Systems for mathematical research.}
Recent systems support mathematical research through long-horizon reasoning, persistent workspaces, and coordinated agents. Aletheia develops and revises natural-language proofs while using literature and computational tools \citep{feng2026e,feng2026d}. AI Co-Mathematician provides an interactive workspace in which researchers and agents retain conjectures, failed attempts, and intermediate artifacts \citep{zheng2026c}. Other systems organize proof search among planners, proposers, critics, and verifiers \citep{an2026,zhao2026,liu2026a,he2026,cao2026a}, while Moonshine and MECA place greater emphasis on constructing conjectures \citep{chen2026d,long2026}. FirstProof and related studies examine lightweight or researcher-directed procedures for attacking unpublished problems \citep{abouzaid2026a,meng2026,corneli2026}. More specialized harnesses encode procedures for computational mathematics, machine-learning theory, and optimization \citep{chen2026c,zhang2026e,kim2026,kim2026b,gong2026,snopov2026}. These systems offer varied architectures for mathematical work; \textsc{Zero} can use them as workflow resources or expose their stages for modification and composition.

\textbf{Specialized resources and mathematical evidence.}
Program-search systems use executable objectives to discover mathematical constructions and algorithms \citep{romera-paredes2024,novikov2025c,lange2025b,assumpcao2026,khrulkov2025}. Recent variants also adapt the hypotheses, strategies, or search procedure used during evolution \citep{chen2026b,luo2026,liu2026,wang2025a,yuksekgonul2026}. Formal-proving systems provide a different resource by producing proof objects checked by a trusted kernel \citep{achim2025,chen2025,wang2026c,ju2026a,tsoukalas2026}. Several studies connect informal reasoning, coding agents, specialized provers, and proof assistants within a single mathematical project \citep{feng2026f,ilin2026,lau2026,sothanaphan2026a}. Other work develops supporting capabilities such as predicting proof progress and retrieving relevant library results \citep{george2026a,gao2025}. \citet{georgiev2025c} manually combine AlphaEvolve, Gemini Deep Think, and AlphaProof so that a programmatically discovered construction is explained and then formally verified. \textsc{Zero} makes such compositions explicit, including their computational checks, formal-verification stages, and researcher decisions.

\textbf{Programmable and adaptive agent workflows.}
Agent workflows are increasingly treated as programmable and optimizable objects. DSPy expresses model pipelines through modules and control flow, while AFlow searches over code-represented workflows \citep{khattab2023,zhang2025f}. XFlow, AgentSPEX, Artic, and FlowAgent make execution structure, state, dependencies, or procedural constraints explicit \citep{li2026c,wang2026f,xu2026a,shi2025}. For mathematical research specifically, ProofCouncil provides an agent-building library for expressing systems as editable conditional DAGs with model calls, computation, deterministic gates, control flow, and human-in-the-loop nodes \citep{schmitt2026}. Related work exposes execution traces to meta-agents or compiles textual skills into executable procedures \citep{yu2026,zhang2026l,liu2026d,guo2026}. Workflows can also be generated from task descriptions \citep{zhang2025e,xu2026b} or optimized using execution feedback \citep{wang-etal-2025-evoagentx,hu2026a,wang2025b,xu2026c,chen2026f,lee2026a,zhang2026j}. Other systems adapt prompts, skills, memory, or agent organization during deployment \citep{karten2026,wong2026a,chen2026e,xue2026}. AFlow and Meta-Harness use repeated scored evaluations to search over workflows or harness code \citep{zhang2025f,lee2026a}; Continual Harness instead adapts within an ongoing episode without resetting the environment \citep{karten2026}. Reported gains from workflow optimization can depend strongly on the chosen representation and baseline \citep{nie2026,cemri2025,xu2026d,gideoni2026}. \textsc{Zero} uses a meta-agent to construct and modify research workflows from a mathematical objective, a researcher-specified procedure, or an existing research system. Successful workflows can be reused and adapted across problems without repeated scored evaluations of complete research runs.

\section{Conclusion and limitations}

\textsc{Zero} makes mathematical research workflows programmable across models,
agents, provers, solvers, and existing systems. It helped settle a twenty-year-old
packing instance, improve Hadwiger--Nelson constructions, resolve questions in
Lagrangian relaxation, and augment research systems. However, limitations
remain. Agentic systems for mathematical research are challenging to evaluate.
Outcomes reflect
workflows, models, tools, and researcher judgment, while consequential runs are
costly to repeat. Claims remain bounded by their validation; explicit checks,
provenance, and researcher oversight remain essential.

\newpage
\bibliographystyle{iclr2027_conference_unsrt}
\bibliography{refs}

\newpage
\appendix
\section{Corpus construction}
\label{app:framework-state}

The corpus contains 230 included papers and 735 extracted mathematical case studies. Screening retained work in which AI contributed to a research-level mathematical result or formalization. Each selected source was processed separately to produce linked problem descriptions, solution approaches, and resource configurations.

The extraction snapshot contains 199 TeX-source packets, five PDF fallbacks, and 26 metadata-only packets. The latter reflect unavailable sources, extraction limits, or rate limits and may omit details of the reported methods. The records describe published claims and their reported validation, not independent reproductions. Repository inspection and local evaluation are separate steps.

A separate \texttt{source-observatory} snapshot queried GitHub for seven categories of mathematical research systems between July 10 and September 10, 2026. It returned 210 results and retained 207 unique candidate repositories after deduplication. Forks and archived repositories were excluded.

\section{Experimental setup, roles, and validation}
\label{app:experimental-setup}

\Cref{tab:study-roles} separates the starting point of each study from
the work performed by \textsc{Zero} and its agents and from subsequent
human review and validation.

\begingroup
\small
\setlength{\tabcolsep}{3pt}
\renewcommand{\arraystretch}{0.92}
\begin{longtable}{@{}p{0.12\textwidth}p{0.22\textwidth}p{0.29\textwidth}p{0.24\textwidth}@{}}
\caption{Starting points, system roles, and validation across the studies.}
\label{tab:study-roles}\\
\toprule
Study & Starting point & Workflow, agents, and tools & Human role and validation \\
\midrule
\endfirsthead
\toprule
Study & Starting point & Workflow, agents, and tools & Human role and validation \\
\midrule
\endhead
\bottomrule
\endfoot

\textbf{Packing}
& Objective and existing Java search code, followed by a researcher-specified loop for studying related problems.
& \textsc{Zero} designed the multi-agent search workflow. Agents explored pairings, optimized placement, and reused or adapted the procedure across related packing problems.
& Researchers supplied the objective, initial code, and later loop. Exact certificates checked the final constructions. For $n=15$, the run used GPT~5.5 for 24 hours and recorded 21M tokens. \\
\textbf{Hadwiger--Nelson}
& Planar objective only, followed by the successful procedure for later adaptations.
& \textsc{Zero} designed the initial workflow and its later adaptations. Agents pursued multiple approaches, developed the improved construction, adapted it to three dimensions, and searched for verified six-color intervals.
& Researchers supplied the objective and later the successful procedure for adaptation. Exact geometric checks and certificates validate the constructions. The studies used GPT~6 Astra, with GPT Pro guidance in the planar study. \\
\textbf{Lagrangian relaxation}
& Researcher-specified search $\rightarrow$ proof $\rightarrow$ verification $\rightarrow$ Lean procedure and a researcher-approved numerical checker.
& \textsc{Zero} turned the procedure into an executable workflow. Agents found counterexamples, developed arguments, and produced Lean formalizations.
& Researchers specified the procedure, approved the numerical checker, and revised the generated exposition. Three developments compiled without admissions and passed axiom and statement checks. \\
\textbf{VALG}
& Existing VALG system and a formal target fixed before formalization.
& \textsc{Zero} coordinated the formalization, repair, and integration workflows. Agents planned and implemented the Lean development.
& Human source review found one construction defect and four statement mismatches. The final development was rebuilt and reviewed. Pi recorded 540.4M tokens. Aristotle telemetry is excluded. \\
\textbf{AutoOPT}
& Existing AutoOPT system and the goal of replacing commercial solvers.
& \textsc{Zero} represented the stages as workflows. Agents implemented open-solver replacements, including the revised BnB-PEP and PSD-separation procedure.
& Recovered results were checked with primal and dual PEPs, analytic comparisons, and reported optimization gaps. \\

\end{longtable}
\endgroup

\section{Discrete rectangle packing and optimality certificates}
\label{app:rectangle-packing}

This appendix defines the rectangle-packing problem studied in
\cref{sec:rectangle-packing} and proves optimality of our construction for
$n=15$. The problem is recorded as
\href{https://oeis.org/A060655}{OEIS A060655}.

\subsection{Problem definition}

Given $n\ge 1$, choose $n$ axis-aligned rectangles whose $2n$ dimensions use
each integer in $\{1,\ldots,2n\}$ exactly once. Both the pairing of lengths
into rectangles and their placement are optimization variables. Each
rectangle may be rotated by $90^\circ$. The objective is to minimize the
side length $S_n$ of an enclosing square. Boundary contact is permitted,
but rectangle interiors must be disjoint.

Write $(w_i,h_i)$ for the oriented dimensions of rectangle $i$, and
$(x_i,y_i)$ for its lower-left corner. The precise optimization problem is
\begin{equation}
\begin{aligned}
 S_n=\min\quad & S \\
 \text{subject to}\quad
 & (w_1,h_1,\ldots,w_n,h_n)
       \text{ is a permutation of }(1,\ldots,2n),\\
 & S>0,\qquad x_i,y_i\ge 0
       && (1\le i\le n),\\
 & x_i+w_i\le S,\qquad y_i+h_i\le S
       && (1\le i\le n),\\
 & (x_i+w_i\le x_j)\ \lor\ (x_j+w_j\le x_i)\\
 & \qquad{}\lor\ (y_i+h_i\le y_j)\ \lor\ (y_j+h_j\le y_i)
       && (1\le i<j\le n).
\end{aligned}
\label{eq:rectangle-packing-definition}
\end{equation}
Initially $S,x_i,y_i$ may be real. The final disjunction requires a
horizontal or vertical separation for every pair of rectangles.
No particular pairing of the side lengths is prescribed.

One may equivalently allow any $2n$ distinct positive integer dimensions.
If their ordered values are $\ell_1<\cdots<\ell_{2n}$, then $\ell_k\ge k$.
Replacing every occurrence of $\ell_k$ by $k$, while preserving the
lower-left corners and orientations, only shrinks the rectangles. Thus
restricting the dimensions to $1,\ldots,2n$ does not increase the optimum.

\subsection{Integer coordinates suffice}

Every feasible real-coordinate packing can be replaced by an
integer-coordinate packing in a square of no greater side length.
To see this, select one satisfied separation inequality for each pair of
rectangles. For every selected horizontal inequality $x_i+w_i\le x_j$,
place an edge $i\to j$ of weight $w_i$ in a horizontal precedence graph.
Add a source with an edge of weight zero to every rectangle.
The graph is acyclic, since a directed cycle would contradict feasibility
by summing inequalities with strictly positive widths.

Let $x_i'$ be the longest-path distance from the source to $i$.
These distances are nonnegative integers, satisfy every selected
horizontal inequality, and obey $x_i'\le x_i$. Apply the same construction
to the selected vertical inequalities to obtain integers $y_i'\le y_i$.
Every rectangle pair retains its selected separation, so the new placement
is feasible. Its required square side
\[
 S'=\max_{1\le i\le n}\{x_i'+w_i,\ y_i'+h_i\}
\]
is an integer and satisfies $S'\le S$. Consequently the minimum exists
and is unchanged if $S,x_i,y_i$ are restricted to integers.

\subsection{Area lower bound and the case \texorpdfstring{$n=15$}{n=15}}

\begin{wraptable}{R}{0.39\textwidth}
 \centering
 \scriptsize
 \setlength{\tabcolsep}{3pt}
 \renewcommand{\arraystretch}{0.9}
 \captionsetup{skip=3pt}
 \caption{Exact certificate for $S_{15}\le 50$. Rows give
 $(w_i,h_i,x_i,y_i)$; dimensions $1,\ldots,30$ occur exactly once.}
 \label{tab:rectangle-n15-certificate}
 \begin{tabular}{rrrr}
  \toprule
  $w_i$ & $h_i$ & $x_i$ & $y_i$ \\
  \midrule
  15 & 16 & 12 & 0 \\
  14 & 17 & 14 & 22 \\
  13 & 18 & 28 & 22 \\
  12 & 19 & 0 & 0 \\
  11 & 20 & 3 & 19 \\
  21 & 10 & 29 & 40 \\
  22 & 9 & 27 & 7 \\
  8 & 24 & 41 & 16 \\
  23 & 7 & 27 & 0 \\
  25 & 6 & 3 & 39 \\
  26 & 5 & 3 & 45 \\
  27 & 4 & 14 & 18 \\
  3 & 29 & 0 & 19 \\
  28 & 2 & 12 & 16 \\
  1 & 30 & 49 & 7 \\
  \bottomrule
 \end{tabular}
\end{wraptable}

The minimum possible total rectangle area pairs the smallest available
length with the largest, recursively. Indeed, if the smallest length $a$
is paired with $b$ and the largest $d$ with $c$, replacing these pairs by
$(a,d)$ and $(b,c)$ changes the area by
\[
 ad+bc-ab-cd=(d-b)(a-c)\le 0.
\]
Induction therefore gives
\begin{equation}
 \sum_{i=1}^n w_i h_i
 \ge \sum_{i=1}^n i(2n+1-i)
 =\frac{n(n+1)(2n+1)}{3}.
 \label{eq:rectangle-minimum-area}
\end{equation}
Containment, disjoint interiors, and the integer-coordinate argument imply
\begin{equation}
 S_n\ge
 \left\lceil\sqrt{\frac{n(n+1)(2n+1)}{3}}\right\rceil.
 \label{eq:rectangle-side-lower-bound}
\end{equation}
This area-minimizing pairing establishes a lower bound; other pairings
remain admissible in the packing search.

For $n=15$, the minimum area is $2480$, and
$49^2<2480<50^2$ gives $S_{15}\ge 50$.
\Cref{tab:rectangle-n15-certificate} supplies a packing in a square of side
$50$, proving
\begin{equation}
 S_{15}=50.
 \label{eq:rectangle-n15-optimum}
\end{equation}
Its actual rectangle area is $2482$. Optimality of the enclosing square
does not require the construction itself to minimize total rectangle area.

The certificate can be checked using only integer comparisons. Verify the
dimension permutation, the containment inequalities with $S=50$, and
the separation disjunction for each of the $\binom{15}{2}=105$ pairs in
\cref{eq:rectangle-packing-definition}. For other values of $n$, a feasible
packing similarly proves an upper bound on $S_n$; it proves optimality
only when accompanied by a matching lower bound.
\WFclear

\subsection{Complete construction inventory}
\label{app:packing-construction-inventory}

\Cref{tab:packing-inventory} accounts for every construction produced in the
packing study.  Here $L$ is the elementary area or volume lower bound.  A dash
means that we claim feasibility only, without a matching lower bound.  The two
entries for each of $n=15$ and $n=16$ in the cuboid family are distinct
constructions.  All coordinates below are integers, so containment and
pairwise interior disjointness can be checked by exact comparisons.

\begin{table}[htbp]
\centering
\scriptsize
\setlength{\tabcolsep}{5pt}
\renewcommand{\arraystretch}{0.92}
\caption{Complete accounting of the packing constructions.  ``Optimal'' means
that the displayed construction attains the stated elementary lower bound.}
\label{tab:packing-inventory}
\begin{tabular}{@{}llrrl@{}}
\toprule
Family & Instance & $S$ & $L$ & Conclusion \\
\midrule
Rectangles & $n=15$ & 50 & 50 & optimal \\
           & $n=18$ & 66 & 65 & gap 1 \\
           & $n=19$ & 71 & 71 & optimal \\
           & $n=20$ & 77 & 76 & gap 1 \\
           & $n=21$ & 82 & 82 & optimal \\
           & $n=22$ & 88 & 88 & optimal \\
           & $n=23$ & 94 & 93 & gap 1 \\
           & $n=24$ & 100 & 99 & gap 1 \\
\addlinespace
Cuboids   & $n=14$   & 43 & -- & feasible \\
          & $n=15$a  & 46 & -- & feasible \\
          & $n=15$b  & 46 & -- & feasible \\
          & $n=16$a  & 50 & -- & feasible \\
          & $n=16$b  & 51 & -- & feasible \\
\addlinespace
Equilateral triangles & $n=8$  & 15 & 15 & optimal \\
          & $n=10$ & 21 & 20 & gap 1 \\
          & $n=12$ & 27 & 26 & gap 1 \\
          & $n=15$ & 37 & 36 & gap 1 \\
          & $n=16$ & 40 & 39 & gap 1 \\
          & $n=17$ & 43 & 43 & optimal \\
          & $n=18$ & 47 & 46 & gap 1 \\
\addlinespace
Tetrahedra & $n=2$  & 3  & 3  & optimal \\
           & $n=3$  & 5  & 4  & feasible \\
           & $n=4$  & 7  & 5  & feasible \\
           & $n=5$  & 9  & 7  & feasible \\
           & $n=6$  & 11 & 8  & feasible \\
           & $n=7$  & 13 & 10 & feasible \\
           & $n=8$  & 15 & 11 & feasible \\
           & $n=9$  & 17 & 13 & feasible \\
           & $n=10$ & 19 & 15 & feasible \\
           & $n=11$ & 21 & 17 & feasible \\
           & $n=12$ & 24 & 19 & feasible \\
\bottomrule
\end{tabular}
\end{table}

\paragraph{Rectangle certificates.}
An entry $(w,h;x,y)$ denotes the closed rectangle
$[x,x+w]\times[y,y+h]$; interiors must be disjoint.  The $n=15$
certificate is already displayed in \cref{tab:rectangle-n15-certificate}.
The remaining seven certificates are as follows.

\begin{table}[p]
\centering
\scriptsize
\setlength{\tabcolsep}{3pt}
\renewcommand{\arraystretch}{1.15}
\caption{Complete certificates for the rectangle constructions with
$18\le n\le24$.  Tuples are $(w,h;x,y)$.}
\label{tab:rectangle-all-certificates}
\begin{tabular}{@{}rrp{0.78\textwidth}@{}}
\toprule
$n$ & $S$ & Certificate \\
\midrule
18 & 66 & \ttfamily (20,18;0,0) (19,17;20,0) (21,16;39,0) (22,15;39,16) (25,14;0,18) (13,26;25,17) (24,12;38,31) (23,11;0,32) (32,10;0,43) (28,9;32,43) (29,8;32,52) (31,7;0,53) (30,6;0,60) (5,27;61,0) (4,33;62,27) (34,3;30,60) (35,2;30,63) (36,1;30,65) \\
19 & 71 & \ttfamily (28,16;20,17) (23,18;48,15) (20,19;0,14) (22,17;25,0) (24,15;47,0) (25,14;0,0) (27,12;13,46) (29,11;40,47) (13,21;0,37) (30,9;13,37) (38,7;0,58) (26,10;43,37) (31,8;38,58) (36,6;1,65) (32,5;37,66) (35,4;34,33) (33,3;1,33) (2,37;69,33) (34,1;0,36) \\
20 & 77 & \ttfamily (31,18;0,0) (23,19;31,0) (21,20;54,0) (24,17;0,18) (25,16;24,19) (26,15;49,20) (28,13;0,35) (29,12;28,35) (30,11;28,47) (40,8;0,58) (14,22;58,35) (32,9;40,58) (27,10;0,48) (34,7;0,66) (35,6;34,67) (5,36;72,35) (37,4;0,73) (38,3;37,73) (2,33;75,0) (39,1;37,76) \\
21 & 82 & \ttfamily (26,19;0,12) (20,24;62,1) (31,15;27,64) (21,22;6,60) (27,17;31,47) (23,18;59,25) (29,14;30,29) (25,16;6,44) (30,13;0,31) (34,11;28,1) (28,12;0,0) (36,9;26,12) (10,32;58,47) (33,8;26,21) (7,37;73,44) (6,38;0,44) (5,35;68,47) (40,4;31,43) (41,3;27,79) (2,39;80,43) (42,1;32,0) \\
22 & 88 & \ttfamily (22,23;0,35) (29,21;0,14) (20,27;0,58) (19,26;53,49) (18,25;20,60) (28,17;31,0) (16,24;22,36) (30,15;29,17) (31,14;0,0) (13,32;59,0) (33,12;40,36) (34,11;53,75) (10,35;72,0) (9,36;78,39) (8,37;38,48) (7,38;46,48) (6,39;82,0) (5,40;73,35) (41,4;31,32) (42,3;3,85) (43,2;45,86) (1,44;87,39) \\
23 & 94 & \ttfamily (23,24;34,0) (25,22;59,22) (26,21;58,44) (27,20;32,24) (28,19;30,44) (29,18;0,44) (17,30;0,62) (31,16;0,28) (32,15;0,13) (33,14;61,65) (34,13;0,0) (35,12;58,10) (36,11;17,81) (37,10;57,0) (38,9;17,72) (39,8;55,79) (40,7;53,87) (41,6;17,63) (5,42;84,22) (4,43;89,22) (44,3;17,69) (45,2;1,92) (1,46;93,10) \\
24 & 100 & \ttfamily (25,24;36,38) (26,23;1,34) (27,22;0,57) (28,21;62,3) (20,29;73,56) (30,19;0,79) (31,18;1,16) (17,32;73,24) (33,16;1,0) (34,15;66,85) (14,35;48,3) (36,13;30,85) (12,37;36,0) (11,38;62,24) (10,39;90,3) (40,9;32,70) (41,8;32,62) (7,42;93,43) (43,6;30,79) (5,44;27,35) (4,45;32,16) (46,3;48,0) (47,2;1,98) (1,48;0,9) \\
\bottomrule
\end{tabular}
\end{table}

\paragraph{Cuboid certificates.}
The cuboid variant uses the dimensions $1,\ldots,3n$ exactly once.  An entry
$(w,h,d;x,y,z)$ denotes an axis-aligned cuboid with the given dimensions and
lower corner, contained in $[0,S]^3$.

\begin{table}[p]
\centering
\scriptsize
\setlength{\tabcolsep}{3pt}
\renewcommand{\arraystretch}{1.15}
\caption{Complete cuboid certificates.  Tuples are $(w,h,d;x,y,z)$.}
\label{tab:cuboid-all-certificates}
\begin{tabular}{@{}llrp{0.73\textwidth}@{}}
\toprule
$n$ & ID & $S$ & Certificate \\
\midrule
14 & -- & 43 & \ttfamily (42,41,1;0,0,0) (2,38,39;40,0,1) (3,35,36;0,0,1) (33,4,32;3,0,1) (5,30,29;17,13,1) (6,27,26;22,16,1) (15,7,40;0,36,1) (37,16,8;3,0,35) (17,9,34;3,4,1) (18,10,31;22,4,1) (11,24,23;28,16,20) (12,28,19;28,14,1) (25,20,13;3,16,30) (14,22,21;3,13,1) \\
15 & a & 46 & \ttfamily (1,44,45;45,0,0) (2,41,42;43,4,0) (3,39,38;40,4,0) (35,4,36;10,0,0) (5,32,33;35,4,0) (30,6,29;7,40,17) (7,26,27;0,20,19) (43,16,8;0,4,38) (40,9,17;0,37,0) (10,18,37;0,0,0) (34,11,19;0,26,0) (31,20,12;7,20,33) (28,21,13;7,18,19) (24,14,23;10,4,15) (25,22,15;10,4,0) \\
15 & b & 46 & \ttfamily (1,45,44;0,0,0) (43,40,2;0,0,44) (39,3,41;1,43,0) (4,42,38;1,0,0) (36,33,5;1,10,39) (34,6,23;12,37,14) (7,20,28;5,22,0) (8,35,18;38,0,0) (9,37,25;37,0,18) (30,10,16;5,0,28) (29,27,11;5,10,28) (32,17,12;5,1,15) (24,19,13;12,18,15) (26,21,14;12,22,0) (31,22,15;5,0,0) \\
16 & a & 50 & \ttfamily (43,1,48;0,49,0) (47,2,45;0,0,0) (42,3,46;0,46,0) (38,4,34;0,2,0) (33,44,5;14,0,45) (6,25,40;44,25,0) (37,35,7;0,6,0) (41,16,8;9,6,27) (9,26,28;0,6,7) (36,19,10;14,2,35) (11,23,27;38,2,0) (12,13,39;0,33,7) (14,31,15;0,2,35) (30,24,17;14,22,28) (32,18,21;12,28,7) (29,22,20;9,6,7) \\
16 & b & 51 & \ttfamily (48,47,1;3,1,50) (44,45,2;4,3,48) (41,3,42;1,0,0) (4,38,39;0,11,11) (5,36,35;46,0,0) (6,33,32;14,11,11) (29,7,30;14,3,17) (46,8,17;0,3,0) (9,43,18;4,3,30) (10,40,19;4,11,11) (20,37,11;0,11,0) (12,21,34;34,11,1) (27,26,13;20,10,35) (14,22,31;20,11,1) (28,15,23;20,36,24) (25,16,24;20,33,0) \\
\bottomrule
\end{tabular}
\end{table}

\paragraph{Equilateral-triangle certificates.}
Use lattice coordinates in
$\Delta_S=\{(u,v):u,v\ge0,\ u+v\le S\}$, embedded along two unit vectors
at angle $60^\circ$.  A tuple $(k,U;a,b)$ has vertices
$(a,b),(a+k,b),(a,b+k)$; a tuple $(k,D;a,b)$ has vertices
$(a+k,b),(a,b+k),(a+k,b+k)$.  Thus each tuple specifies a complete
equilateral triangle of side $k$.

\begin{table}[p]
\centering
\scriptsize
\setlength{\tabcolsep}{3pt}
\renewcommand{\arraystretch}{1.15}
\caption{Complete equilateral-triangle certificates.  Tuples are
$(k,\text{orientation};a,b)$.}
\label{tab:equilateral-all-certificates}
\begin{tabular}{@{}rrp{0.78\textwidth}@{}}
\toprule
$n$ & $S$ & Certificate \\
\midrule
8 & 15 & \ttfamily (1,D;0,6) (2,U;5,8) (3,D;2,7) (4,U;1,6) (5,U;0,10) (6,D;1,0) (7,U;0,0) (8,U;7,0) \\
10 & 21 & \ttfamily (1,U;0,10) (2,U;0,19) (3,D;8,6) (4,U;11,6) (5,D;10,1) (6,U;15,0) (7,U;8,1) (8,D;0,1) (9,U;0,0) (10,U;1,9) \\
12 & 27 & \ttfamily (1,U;0,12) (2,U;4,8) (3,U;1,12) (4,D;0,8) (5,U;13,0) (6,D;6,0) (7,D;11,0) (8,U;10,8) (9,U;18,0) (10,D;0,6) (11,U;0,16) (12,U;0,0) \\
15 & 37 & \ttfamily (1,D;11,12) (2,U;11,13) (3,U;18,1) (4,U;15,0) (5,D;7,17) (6,D;0,23) (7,U;7,22) (8,U;0,29) (9,U;11,4) (10,U;14,12) (11,D;0,4) (12,D;12,0) (13,U;24,0) (14,U;0,15) (15,U;0,0) \\
16 & 40 & \ttfamily (1,U;0,8) (2,D;1,4) (3,D;0,6) (4,D;4,0) (5,U;3,4) (6,D;3,3) (7,U;0,0) (8,U;9,0) (9,D;9,0) (10,U;18,0) (11,D;17,0) (12,U;28,0) (13,D;0,12) (14,U;14,11) (15,U;0,25) (16,U;0,9) \\
17 & 43 & \ttfamily (1,U;6,15) (2,D;11,21) (3,U;18,12) (4,U;13,20) (5,U;17,21) (6,D;11,20) (7,U;11,15) (8,D;13,12) (9,U;21,12) (10,U;0,16) (11,D;0,15) (12,D;18,0) (13,U;30,0) (14,U;16,0) (15,D;1,0) (16,U;0,0) (17,U;0,26) \\
18 & 47 & \ttfamily (1,D;19,26) (2,D;21,17) (3,U;21,19) (4,D;20,19) (5,D;15,10) (6,U;24,17) (7,D;23,10) (8,D;13,14) (9,U;21,10) (10,D;20,0) (11,U;12,23) (12,D;0,22) (13,U;0,34) (14,U;15,1) (15,D;0,1) (16,U;0,0) (17,U;30,0) (18,U;0,16) \\
\bottomrule
\end{tabular}
\end{table}

\paragraph{Tetrahedron certificates.}
Use barycentric coordinates
$\Sigma_S=\{q\in\mathbb{R}_{\ge0}^4:\sum_iq_i=S\}$.  For anchor $a$,
the tuple $(k,U;a_1,a_2,a_3,a_4)$ is the convex hull of
$a+k e_i$ for $i=1,\ldots,4$.  The tuple $(k,D;a_1,a_2,a_3,a_4)$ is the
convex hull of $a+k(\mathbf{1}-e_i)$ for $i=1,\ldots,4$.  These are regular
tetrahedra of side proportional to $k$ in a containing regular tetrahedron
of side proportional to $S$.

\begin{table}[p]
\centering
\scriptsize
\setlength{\tabcolsep}{3pt}
\renewcommand{\arraystretch}{1.12}
\caption{Complete tetrahedron certificates.  Tuples are
$(k,\text{orientation};a_1,a_2,a_3,a_4)$.}
\label{tab:tetrahedron-all-certificates}
\begin{tabular}{@{}rrp{0.78\textwidth}@{}}
\toprule
$n$ & $S$ & Certificate \\
\midrule
2 & 3 & \ttfamily (1,D;0,0,0,0) (2,U;0,0,0,1) \\
3 & 5 & \ttfamily (1,U;1,1,1,1) (2,U;0,0,3,0) (3,U;0,0,0,2) \\
4 & 7 & \ttfamily (1,U;1,1,2,2) (2,U;0,2,2,1) (3,U;0,0,4,0) (4,U;0,0,0,3) \\
5 & 9 & \ttfamily (1,U;1,1,3,3) (2,U;0,2,3,2) (3,U;4,2,0,0) (4,U;0,0,5,0) (5,U;0,0,0,4) \\
6 & 11 & \ttfamily (1,D;1,1,1,5) (2,D;3,1,0,1) (3,U;2,1,2,3) (4,U;0,0,1,6) (5,U;3,3,0,0) (6,U;0,0,5,0) \\
7 & 13 & \ttfamily (1,D;2,2,3,3) (2,D;7,0,0,0) (3,D;4,0,0,0) (4,U;9,0,0,0) (5,U;4,4,0,0) (6,U;2,0,5,0) (7,U;0,1,0,5) \\
8 & 15 & \ttfamily (1,U;0,2,6,6) (2,U;0,8,0,5) (3,U;0,3,5,4) (4,U;6,4,0,1) (5,U;4,1,3,2) (6,U;0,6,2,1) (7,U;0,0,8,0) (8,U;0,0,0,7) \\
9 & 17 & \ttfamily (1,D;0,0,10,4) (2,U;3,7,0,5) (3,D;0,4,4,0) (4,D;4,0,0,1) (5,U;2,0,10,0) (6,U;0,0,0,11) (7,U;1,1,4,4) (8,U;0,9,0,0) (9,U;8,0,0,0) \\
10 & 19 & \ttfamily (1,U;8,0,8,2) (2,U;2,9,3,3) (3,D;0,6,2,2) (4,U;2,2,7,4) (5,D;1,0,1,2) (6,U;0,6,5,2) (7,U;1,11,0,0) (8,U;0,0,11,0) (9,U;6,2,2,0) (10,U;0,0,0,9) \\
11 & 21 & \ttfamily (1,U;0,0,3,17) (2,U;0,3,0,16) (3,U;0,0,0,18) (4,U;0,5,9,3) (5,U;6,7,2,1) (6,U;5,2,7,1) (7,D;0,0,0,0) (8,U;0,0,13,0) (9,U;0,12,0,0) (10,U;11,0,0,0) (11,U;0,1,2,7) \\
12 & 24 & \ttfamily (1,D;0,0,10,11) (2,U;0,2,10,10) (3,U;0,7,5,9) (4,U;0,4,8,8) (5,U;4,7,8,0) (6,U;10,8,0,0) (7,U;17,0,0,0) (8,D;0,0,0,0) (9,U;8,1,3,3) (10,U;0,10,2,2) (11,U;0,0,12,1) (12,U;0,0,0,12) \\
\bottomrule
\end{tabular}
\end{table}

For the equilateral and tetrahedral families, the bounds in
\cref{tab:packing-inventory} follow respectively from
$S^2\ge\sum_{k=1}^n k^2$ and $S^3\ge\sum_{k=1}^n k^3$.
All displayed certificates use each required side length exactly once.
\FloatBarrier

\section{Hadwiger--Nelson variants: definitions and objectives}
\label{app:hadwiger-nelson}

This appendix specifies the three construction problems studied in
\cref{sec:hadwiger-nelson}: almost-five-coloring of the plane,
almost-14-coloring of three-dimensional space, and the continuum of
six-colorings of the plane. Throughout, distance means Euclidean distance.
A proper unit-distance $k$-coloring of $\mathbb{R}^n$ is a map
$c:\mathbb{R}^n\to\{1,\ldots,k\}$ such that
\begin{equation}
  \|x-y\|_2=1 \quad\Longrightarrow\quad c(x)\ne c(y)
  \qquad\text{for every }x,y\in\mathbb{R}^n.
  \label{eq:hn-proper-coloring}
\end{equation}
The least such $k$ is the chromatic number $\chi(\mathbb{R}^n)$;
the classical Hadwiger--Nelson problem asks for $\chi(\mathbb{R}^2)$.
The variants below either permit an explicitly measured uncolored region
or change the distance forbidden in one color class.

\subsection{Almost-colorings and the removed fraction}
\label{app:hn-almost}

An \emph{almost-$k$-coloring} consists of a measurable removed set
$R\subseteq\mathbb{R}^n$ and a measurable map
$c:\mathbb{R}^n\setminus R\to\{1,\ldots,k\}$ satisfying
\cref{eq:hn-proper-coloring} for every pair of points in its domain.
Equivalently, extend $c$ to all of $\mathbb{R}^n$ by assigning the label $0$
to $R$. The exact constraint is then
\begin{equation}
  c:\mathbb{R}^n\to\{0,1,\ldots,k\},\qquad
  \|x-y\|_2=1 \quad\Longrightarrow\quad
  c(x)\ne c(y)\ \text{or}\ c(x)=c(y)=0.
  \label{eq:hn-almost-coloring}
\end{equation}
Thus there are $k$ constrained colors and one unconstrained removal label.
This is the discrete coloring underlying the additional-color formulation
of \citet[Section~3.3]{mundinger2025}.

For the measurable periodic constructions considered here, let
$A\in\mathbb{R}^{n\times n}$ be invertible and let
$\Lambda=A\mathbb{Z}^n$ be a period lattice, so that
$c(x+Az)=c(x)$ for every $x\in\mathbb{R}^n$ and $z\in\mathbb{Z}^n$.
Choose the half-open fundamental cell $F=A[0,1)^n$.
Writing $\mu_n$ for $n$-dimensional Lebesgue measure, the \emph{removed fraction}
is
\begin{equation}
  \rho(c,A)
  =\frac{\mu_n(R\cap F)}{\mu_n(F)}
  =\frac{1}{|\det A|}\int_F \mathbf{1}_{\{c(x)=0\}}\,\mathrm{d}x.
  \label{eq:hn-removed-fraction}
\end{equation}
This fraction is independent of the choice of fundamental cell for the
period lattice. It is also the limiting fraction removed from expanding
Euclidean boxes. The periodic optimization objective is
\begin{equation}
  \rho^{\mathrm{per}}_{n,k}=\inf_{(c,A)}\rho(c,A),
  \label{eq:hn-periodic-objective}
\end{equation}
where the infimum ranges over all invertible $A$ and measurable,
$A\mathbb{Z}^n$-periodic $c$ satisfying \cref{eq:hn-almost-coloring}.
An explicit admissible construction supplies an upper bound on this
infimum; optimizing within a chosen representation need not attain it.
Periodicity specifies the class of constructions evaluated here, rather
than a requirement of the underlying unit-distance problem.

\paragraph{Planar almost-five-coloring.}
Here $(n,k)=(2,5)$: five color classes must avoid unit distance, while
$R=c^{-1}(0)$ is the uncolored part of the plane. The objective is to
minimize its area fraction $\rho(c,A)$, or equivalently maximize the colored
fraction $1-\rho(c,A)$. \citet{parts2020coloring} studied this question for
five and six colors. The five-color construction of
\citet[Sections~2 and~4.1]{mundinger2025} reduced the reported removed
fraction from approximately $4.0060\%$ to $3.7356\%$.
These are construction bounds, not claimed optima.

\paragraph{Three-dimensional almost-14-coloring.}
Here $(n,k)=(3,14)$: the map takes values in $\{0,1,\ldots,14\}$,
and each of the fourteen nonzero color classes must avoid unit distance
in $\mathbb{R}^3$. The objective is the removed \emph{volume} fraction
in \cref{eq:hn-removed-fraction}. This combines the higher-dimensional
unit-distance problem with the almost-coloring relaxation.
\citet[Section~4.3 and Appendix~D]{mundinger2025} report an
almost-14-coloring with removed fraction $3.4622\%$.
A construction with a nonempty removed region does not by itself give a
proper 14-coloring of all of $\mathbb{R}^3$.

\subsection{The continuum of six-colorings}
\label{app:hn-six-colorings}

For positive numbers $d_1,\ldots,d_k$, a coloring
$c:\mathbb{R}^2\to\{1,\ldots,k\}$ has \emph{type}
$(d_1,\ldots,d_k)$ if
\begin{equation}
  c(x)=c(y)=i \quad\Longrightarrow\quad \|x-y\|_2\ne d_i
  \qquad\text{for every }x,y\in\mathbb{R}^2\text{ and }i\in\{1,\ldots,k\}.
  \label{eq:hn-coloring-type}
\end{equation}
Each color has its own forbidden distance. The six-color variant fixes
$(d_1,\ldots,d_6)=(1,1,1,1,1,d)$ and asks which $d>0$ are realizable.
The \emph{continuum of six-colorings}, or \emph{six-realizable set}, is
\begin{equation}
  X_6=\bigl\{d>0:\text{there exists a coloring of }\mathbb{R}^2
                   \text{ of type }(1,1,1,1,1,d)\bigr\}.
  \label{eq:hn-six-realizable-set}
\end{equation}
All points receive a color, including boundary points; there is no removed
region. The sixth color must avoid distance $d$, although it may contain
unit-distance pairs when $d\ne1$. In particular,
$1\in X_6$ would imply $\chi(\mathbb{R}^2)\le6$.
The definition of $X_6$ does not impose measurability or periodicity;
a valid measurable periodic construction is one way to establish membership.

\paragraph{Origin and difficulty.}
\citet{soifer1994six} posed the problem of determining $X_6$.
Soifer's discussion in \emph{Open Problems in Mathematics}
\citep{nash2018open} describes this problem as
``still open and extremely difficult.''
The previously established interval was
$[\sqrt{2}-1,\,1/\sqrt{5}]\subseteq X_6$.
\citet[Theorem~1.1]{mundinger2024} extended it to
\begin{equation}
  [0.354,\,0.657]\subseteq X_6,
  \label{eq:hn-six-color-baseline}
\end{equation}
the first reported extension in thirty years.
The term ``continuum'' names the realizability problem; it does not assume
that the entire set $X_6$ is a single interval.

\paragraph{What an interval construction establishes.}
To certify $I\subseteq X_6$ for an interval $I\subset(0,\infty)$, it suffices
to construct a family satisfying
\begin{equation}
  \text{for every }d\in I\text{ there exists }c_d
       \text{ of type }(1,1,1,1,1,d).
  \label{eq:hn-family-quantifiers}
\end{equation}
The coloring may depend on $d$. A single coloring valid for every $d\in I$
is a stronger witness: its sixth color avoids every distance in $I$
simultaneously. The two constructions in \citet{mundinger2024}
illustrate this distinction: one varies with $d$ over $[0.354,0.553]$,
whereas the other is fixed over $[0.418,0.657]$.
The construction objective is to certify additional values or intervals
in $X_6$, for example by lowering a known interval's lower endpoint or
raising its upper endpoint. Establishing new members does not characterize
all of $X_6$ or exclude values outside the certified range.

\subsection{Pointwise validity of periodic constructions}
\label{app:hn-validity}

All three variants require constraints for \emph{every} relevant pair of
points. For a periodic construction, set
$P_i=F\cap c^{-1}(i)$. The complete color class is
$\bigcup_{z\in\mathbb{Z}^n}(P_i+Az)$, and its forbidden-distance condition is
exactly
\begin{equation}
  \|x-y+Az\|_2\ne d_i
  \qquad\text{for every }x,y\in P_i\text{ and }z\in\mathbb{Z}^n.
  \label{eq:hn-periodic-validity}
\end{equation}
For the almost-colorings, $d_i=1$ for $i=1,\ldots,k$ and the removal
label is unrestricted. For six-colorings, the six distances are as in
\cref{eq:hn-six-realizable-set}. This formulation includes pairs crossing
fundamental-cell boundaries and all lattice translates. Any reduction to
finitely many geometric checks must justify why the remaining translates
cannot realize a forbidden distance.

Boundary assignments are part of the coloring: sets of measure zero do not
change the removed fraction, but can still contain a forbidden pair.
Similarly, a low sampled conflict rate or a small neural training loss is
not a substitute for \cref{eq:hn-periodic-validity}. The reported
almost-coloring objective is the measure of the removed set in a valid
construction; an interval claim for six-colorings must cover every parameter
value in that interval, including any claimed endpoints.

\section{Geoffrion counterexamples and formal certificates}
\label{app:geoffrion-counterexamples}

We give the three constructions used in \cref{sec:geoffrion}. As in \citep{dey2025}, $v^\star$ denotes the infimum over $\operatorname{conv}(X)$ subject to $Ax\geq b$, and $\bar v^\star$ uses its closure. Neither notation denotes the original integer optimum. The Lagrangian convention is $c^\top x+\lambda^\top(b-Ax)$ with $\lambda\geq0$.

\subsection{Two rational constraints}
\label{app:geoffrion-two-rows}

Let $\ell(u,v)=\sqrt2u+v$ and
\[
K=\{(u,v,r,z)\mid 0\leq z\leq1,\ r\geq0,\ \ell(u,v)\geq0,
                      r\ell(u,v)\geq(1-z)^2\},
\qquad X=K\cap\mathbb Z^4.
\]
The last three conditions express positive semidefiniteness of the matrix with diagonal entries $r,\ell(u,v)$ and off-diagonal entry $1-z$. Thus $K$ is closed and convex. We minimize $z$ subject to $u\leq0$ and $v\leq0$. On this constraint set, $\ell=0$ forces $u=v=0$ and then $z=1$. Since $\overline{\operatorname{conv}}(X)\subseteq K$ and $(0,0,0,1)\in X$, the integer optimum and both convexified values are one. The unconstrained infimum over $X$ is zero, attained, for example, at $(1,-1,3,0)$.

The projection of the $z=0$ integer points onto $(u,v)$ is exactly
\[
L=\{(u,v)\in\mathbb Z^2\mid\sqrt2u+v>0\}.
\]
Indeed, any such pair can be extended by an integer $r\geq1/\ell(u,v)$. Write $n=(\sqrt2,1)$. For nonnegative multipliers, the dual function is
\[
g(\lambda)=\inf_{x\in X}(z+\lambda_1u+\lambda_2v)
=\begin{cases}
0,&\lambda\in\mathbb R_+ n,\\
-\infty,&\lambda\notin\mathbb R_+ n.
\end{cases}
\]
To prove the first case, write $\lambda=tn$ with $t\geq0$. The objective is nonnegative on $X$. The integers defined by $p_k+q_k\sqrt2=(1+\sqrt2)^{2k+1}$ satisfy $p_k^2-2q_k^2=-1$, so
\[
0<\sqrt2q_k-p_k=\frac{1}{\sqrt2q_k+p_k}\longrightarrow0.
\]
Taking $(u,v)=(q_k,-p_k)$ and a sufficiently large integer $r$ gives $z=0$ points whose Lagrangian values tend to zero. For the second case, the open cone $\{d\mid n\cdot d>0,\ \lambda\cdot d<0\}$ is nonempty. Otherwise $\lambda$ would vanish on $\ker(n)$ and be a nonnegative multiple of $n$. The cone contains an integer vector $d$, and the points $(kd_1,kd_2,1,0)$ belong to $X$ for sufficiently large integers $k$, with Lagrangian values tending to $-\infty$. Consequently $v^L=0<1=\bar v^\star=v^\star$.

\subsection{Removing attainment}
\label{app:geoffrion-nonattainment}

For integers $k\geq1$, set $\ell_k(r)=(2k+1-r)/(k(k+1))$ and define
\[
C_0=\{(r,s,t)\in\mathbb R^3\mid
r\geq1,\ s\leq0,\ t\geq-1,\ t\geq\ell_k(r)+ks\text{ for all }k\geq1\}.
\]
This set is closed and convex. On $s=0$, its lower boundary is $f(r)=\sup_k\ell_k(r)$, with $f(r)=\ell_k(r)$ for $r\in[k,k+1]$. This follows by comparing consecutive lines,
\[
\ell_k(r)-\ell_{k+1}(r)=\frac{2(k+1-r)}{k(k+1)(k+2)}.
\]
Thus $f(k)=1/k$, and $f(r)>0$ for every finite $r\geq1$. Minimizing $t$ over $C_0$ with the additional constraint $s\geq0$ has infimum zero and no minimizer. The set is locally polyhedral. In a bounded box with $r\leq R$, choose an integer $N>R+1$. For each $r$, an index $j\leq N$ attains the upper envelope. For $k>N$, $\ell_k(r)\leq\ell_j(r)$ and $ks\leq js$, so only finitely many defining inequalities are needed within the box.

For each $\lambda\geq0$, the infimum of $t-\lambda s$ over $C_0$ is $-1$. The lower bound follows from $t\geq-1$ and $s\leq0$. For the reverse bound, fix $\varepsilon>0$. For all sufficiently large $r$, $(r,-\varepsilon,-1)\in C_0$. To see this, $\ell_k(r)\leq2/(k+1)$ handles all sufficiently large $k$ in the inequalities $\ell_k(r)-k\varepsilon\leq-1$, and increasing $r$ handles the finitely many remaining indices. Hence the infimum is at most $-1+\lambda\varepsilon$, and letting $\varepsilon$ tend to zero proves the claim.

To obtain an integer instance, define
\[
T(x_1,x_2,x_3,x_4)
=(x_1+\sqrt2x_4,\ x_2+\sqrt3x_4,\ x_3+\sqrt6x_4),
\qquad X=T^{-1}(C_0)\cap\mathbb Z^4.
\]
We have $\overline{\operatorname{conv}}(X)=T^{-1}(C_0)$. The inclusion from left to right follows from closedness and convexity. For the reverse inclusion, put $\theta=(\sqrt2,\sqrt3,\sqrt6)$. The rational independence of $1,\sqrt2,\sqrt3,\sqrt6$ implies by Kronecker density that integer translates $p+q\theta$ approximate any point of $\mathbb R^3$ with $q$ arbitrarily large positive or negative. For an interior point $y\in C_0$, choose integer points $a_j^\pm=(p_j^\pm,q_j^\pm)$ with $Ta_j^\pm\to y$ and $q_j^\pm\to\pm\infty$. They eventually lie in $X$. For any fixed fourth coordinate $\tau$, take the convex combination with weight
\[
\alpha_j=\frac{\tau-q_j^-}{q_j^+-q_j^-}.
\]
Its fourth coordinate is $\tau$ and its image under $T$ tends to $y$, so it converges to the unique point with that image and fourth coordinate. This proves inclusion of every fiber over the interior. The point $(2,-1,0)$ has an $\ell_\infty$ neighborhood of radius $1/10$ in $C_0$. Interpolating toward it and taking limits extends the inclusion to the boundary. Local polyhedrality of $T^{-1}(C_0)$ follows because the image of a bounded box under $T$ is bounded.

Set $A=(0,1,0,\sqrt3)$, $b=0$, and $c=(0,0,1,\sqrt6)$. The constraint $Ax\geq0$ and objective $c^\top x$ become $s\geq0$ and $t$ under $T$. Therefore $\bar v^\star=0$ is not attained. The infimum of a continuous linear function is unchanged by taking the closed convex hull, so every Lagrangian subproblem has value $-1$ and $v^L=-1$. The integer problem is feasible at $(1,0,1,0)$. Integer feasibility forces $x_2=x_4=0$, and then its positive integer objective has minimum one. This gives the required nonattainment counterexample with real constraint and objective coefficients.

\subsection{A finitely described polyhedral example}
\label{app:geoffrion-polyhedral}

In coordinates $(u,v,r,y,z)$, define the polyhedron
\[
Q=\left\{(u,v,r,y,z)\in\mathbb R^5\ \middle|\
\begin{aligned}
&\sqrt2u+v\geq0,\quad r\geq u,\quad r\geq-u,\quad 0\leq z\leq1,\\
&\tfrac14-\tfrac z4\leq y-\sqrt3u\leq\tfrac34+\tfrac z4
\end{aligned}\right\}.
\]
Set $X=Q\cap\mathbb Z^5$ and minimize $z$ subject to $u\leq0$ and $v\leq0$. The unconstrained infimum is zero, attained at $(1,-1,1,2,0)$. The additional constraints force $u=v=0$. At $z=0$, the strip would require an integer $y\in[1/4,3/4]$, which is impossible. The point $(0,0,0,0,1)$ is feasible, so the integer optimum is one.

The closed-convexified value is also one. Suppose convex combinations $x_j\in\operatorname{conv}(X)$ converge to $(0,0,r,y,z)$ with $z<1$. Since integer points have $z\in\{0,1\}$, the weight on their $z=0$ terms tends to $\alpha=1-z>0$. The bound $r_i\geq|u_i|$ and boundedness of the averaged $r$-coordinates imply that, for a sufficiently large fixed $M$, at least $\alpha/4$ of this weight has $|u_i|\leq M$. On these $z=0$ points, $\sqrt2u_i+v_i$ has a positive lower bound $\eta_M$. Equality to zero would force $u_i=v_i=0$, contradicting the strip condition, and only finitely many integer $u_i$ occur. All other terms have nonnegative $\sqrt2u_i+v_i$. Thus $\sqrt2u_j+v_j\geq\alpha\eta_M/4$, contradicting convergence to zero. It follows that every closed-convexified feasible point has $z\geq1$. The feasible integer point above then gives $v^\star=\bar v^\star=1$.

For the dual value, write $d=\lambda_1-\sqrt2\lambda_2$. Choose nonzero integers $u$ with $\{\sqrt3u\}\in[1/4,3/4]$ and set
\[
v=\lceil-\sqrt2u\rceil,\quad r=|u|,\quad
y=\lfloor\sqrt3u\rfloor+1,\quad z=0.
\]
These points lie in $X$ and have Lagrangian value $du+\lambda_2\{\sqrt2u\}$. Irrational rotation provides admissible $u$ arbitrarily far in both directions. If $d\ne0$, choosing the appropriate direction makes this value tend to $-\infty$. If $d=0$, the Lagrangian is nonnegative everywhere on $X$. Joint density of $(\sqrt2u,\sqrt3u)$ modulo one supplies admissible points with $\{\sqrt2u\}\to0$, proving that its infimum is zero. Hence $v^L=0<1=\bar v^\star=v^\star$.

The polyhedron $Q$ is genuinely non-rational. Its slice $z=1$, projected onto $(u,y)$, is the strip $0\leq y-\sqrt3u\leq1$, whose recession line has irrational slope. Such a strip cannot be a projection of a rational polyhedron. The stronger assertion that $X$ cannot equal the integer points of any rational polyhedron follows from semilinearity. The corresponding integer strip is infinite but contains no infinite arithmetic progression with a nonzero integer direction, since boundedness of $y-\sqrt3u$ would require an integer direction $(a,b)$ satisfying $b=\sqrt3a$. It is therefore not semilinear, whereas projections of the integer points of rational polyhedra are semilinear. This argument is separate from the Lean value certificate.

\subsection{Formalization and verification}
\label{app:geoffrion-artifacts}

Formalization used a workflow separate from the mathematical prover--verifier procedure. Workers completed Lean proof obligations and used compiler feedback to repair them. The recorded formalization gates checked compilation, absence of admissions and custom axioms, and preservation of frozen target statements. The nonattainment proof initially lacked the required two-sided density lemma. Aristotle supplied a torus-density development, and this result was reused in the final five-variable project. The collected projects report successful checks with axiom dependencies restricted to \texttt{propext}, \texttt{Classical.choice}, and \texttt{Quot.sound}.

The five-variable certificate proves the unconstrained, integer, closed-convexified, and dual values. The ordinary convexified value follows by inclusion between the integer set and its closed convex hull.

\section{Additional workflow representations}
\label{app:firstproof-workflows}

\begin{figure}[t]
  \centering
\begin{lstlisting}[
    basicstyle=\ttfamily\scriptsize,
    frame=single,
    breaklines=true,
    columns=fullflexible,
    keepspaces=true,
    showstringspaces=false,
    xleftmargin=0.5em,
    xrightmargin=0.5em
  ]
{
  "version": 1,
  "name": "prover-verifier",
  "inputs": {
    "problem": { "required": true, "schema": { "type": "string" } }
  },
  "profiles": {
    "prover": { "kind": "pi" }, "verifier": { "kind": "codex" }
  },
  "steps": [{
    "id": "proof_loop",
    "kind": "loop",
    "maxIterations": 3,
    "until": { "ref": "steps.verify.json.passed", "op": "eq", "value": true },
    "steps": [
      {
        "id": "prove", "kind": "agent", "profile": "prover",
        "prompt": "Prove {input.problem}. Address this prior review: {steps.verify.json.feedback?}"
      },
      {
        "id": "verify", "kind": "agent", "profile": "verifier",
        "prompt": "Check this proof: {steps.prove.output}",
        "resultSchema": { "type": "object", "required": ["passed", "feedback"],
          "properties": { "passed": { "type": "boolean" }, "feedback": { "type": "string" } } }
      }
    ]
  }]
}
\end{lstlisting}
  \caption{A minimal executable prover--verifier loop in \textsc{Zero}'s Herdr workflow format. Rejected proofs and verifier feedback are available to the next prover iteration; the loop stops when the verifier accepts or fails after three attempts.}
  \label{fig:minimal-prover-verifier}
\end{figure}

In addition to evolutionary program improvement, we represented prover--verifier loops and IMProofBench ProofCouncil, UCLA Moonshot, and Princeton Momus, the three FirstProof Batch~2 multi-agent submissions, as workflows \citep{abouzaid2026b}.
The representations expose agent roles, resource assignments, information exchange, persistent artifacts, review stages, and continuation conditions as workflow components.
The Princeton representation includes parallel attempts, synthesis, separate reviews, a shared notebook, and a conjecture stage triggered by stagnation.
Mathematicians reviewed each workflow for fidelity to the published system description.
We also ran all three FirstProof workflows on a selected Batch~2 problem and had their outputs independently assessed for correctness.

These executions evaluate the represented procedures on a common task, rather than reproduce the original submissions under their reported models and budgets.
Our Princeton representation uses a smaller default search budget, omits a child-lineage conjecture mode, and requires explicit model assignments for cross-provider review.
The workflows allow individual workers and review stages to be replaced, extended, or composed with other procedures.

\section{VALG formalization and validation}
\label{app:valg-formal-validation}

\subsection{Formal target and implementation}

The target in Section~\ref{sec:harness-augmentation} includes a concrete non-adaptive one-bit protocol, a deterministic sample size, and a uniform probability guarantee in all three moment regimes. The development also includes two baseline reductions. It establishes an upper bound, not a minimax lower bound. The source statement was fixed before formalization.

Let $\mathcal D(k,\lambda,\sigma)$ be the laws on $\mathbb R$ with mean $\mu(D)\in[-\lambda,\lambda]$ and $\mathbb E_D|X-\mu(D)|^k\leq\sigma^k$. We formalized the following upper bound.

\begin{candidate}[Fully non-adaptive one-bit mean estimation]

For every fixed real $k>1$, there are constants $c_k,C_k>0$ such that, for
known $\lambda\geq\sigma>0$, $0<\epsilon\leq c_k\sigma$, and
$0<\delta<1/2$, a fully non-adaptive protocol using one precommitted Borel
query bit per independent observation returns $\widehat\mu$ with
\[
 \sup_{D\in\mathcal D(k,\lambda,\sigma)}
 \Pr_D\!\left(|\widehat\mu-\mu(D)|>\epsilon\right)\leq\delta.
\]
Its deterministic sample size satisfies
\[
 n\leq C_k\!\left[\log\frac{\lambda}{\sigma}+
 \begin{cases}
 \dfrac{\sigma^2}{\epsilon^2}\log\dfrac1\delta, & k>2,\\[0.5em]
 \dfrac{\sigma^2}{\epsilon^2}\log\dfrac{\sigma}{\epsilon}
       \log\dfrac1\delta, & k=2,\\[0.5em]
 \left(\dfrac{\sigma}{\epsilon}\right)^{k/(k-1)}
       \log\dfrac1\delta, & 1<k<2.
 \end{cases}\right]
\]

\end{candidate}

Target selection and proof planning compared the one-bit theorem with a Pfaffian alternative. The one-bit theorem supplied more of the required probability and algorithmic structure, and the SLT library provided relevant measure-theoretic results. The planning workflow divided the proof into modules and reviewed the mathematical arguments and proposed Lean interfaces. A persistent Pi \texttt{/goal} run implemented the proof using compiler feedback.

\subsection{Source review and repairs}

The first complete development compiled, but source review found a defect in an auxiliary probability law. The law had been defined by the pushforward that a later theorem was intended to establish. Although the outer probability bound used the primitive law directly, this did not supply the intended construction of the auxiliary law. A repair workflow specified that law separately and proved the required identity.

A further review found four discrepancies with the source. The variance constants differed, the public theorem omitted design conditions, the probability guarantee lacked the required real-valued formulation, and the baseline interfaces omitted several identities. Separate workers repaired these issues. An integration agent combined the changes and rebuilt the development.

The final development contains 36 modules and 7,853 nonblank, noncomment lines and compiles without admissions in the pinned Lean 4.32.0 environment. Local checks examined the declarations and axiom dependencies. Human review and a separate GPT Pro review compared the formal statement and construction with the source. GPT Pro did not have Lean available and did not independently reproduce the build. Its assessment was source review, with compilation and axiom logs supplied as supporting evidence.

\subsection{Recorded model use}

Table~\ref{tab:valg-formalization-cost} reports Pi session tokens, including cache-read context. These counts are neither unique generated tokens nor monetary costs. Aristotle jobs lack comparable token telemetry and are excluded.

\begin{table}[h]
  \centering
  \small
  \caption{Recorded Pi model use for VALG formalization and review, including cached context.}
  \label{tab:valg-formalization-cost}
  \begin{tabular}{lr}
    \toprule
    Stage & Pi session tokens \\
    \midrule
    Planning and reviews & 122.4M \\
    Persistent formalization & 394.6M \\
    Auxiliary-law repair and review & 6.35M \\
    Further repairs, integration, and reviews & 17.0M \\
    \midrule
    Total (rounded) & 540.4M \\
    \bottomrule
  \end{tabular}
\end{table}

\section{AutoOPT with open solvers}
\label{app:autoopt-open-backend}

\subsection{Solver replacement}

AutoOPT's numerical procedure evaluates fixed methods through performance estimation problems (PEPs), searches locally over algorithm coefficients, and uses branch and bound for global method design. We used Julia 1.11.1 and JuMP 1.31.1 with Clarabel 0.11.1, Ipopt 1.15.0, and SCIP 10.0.3 through SCIP.jl 0.12.8. Table~\ref{tab:autoopt-open-stages} lists their roles.

The global stage required more than a solver substitution. A direct formulation with semidefinite slack $Z=PP^\top$ found candidate solutions but gave weak lower bounds. We implemented the two-pass BnB-PEP procedure. The first pass keeps $Z$ explicit. When a candidate has an eigenpair $(\lambda,u)$ with $\lambda<-10^{-7}$, a SCIP constraint handler adds
\[
u^\top Z u\geq0.
\]
This inequality is valid for positive-semidefinite matrices and excludes the violating candidate. A second pass uses the factorization $Z=PP^\top$ to check the candidate method against the lower bound.

The implementation reconstructs the computation from the published equations and available BnB-PEP implementation. It is not a replay of the original AutoOPT runs. For horizons $N=3,4,5$, it retains heuristic support restrictions on interpolation multipliers and the Cholesky factor. The resulting gaps apply to those restricted search problems.

\begin{table}[h]
  \centering
  \small
  \caption{Open replacements and their validation in the AutoOPT reproduction.}
  \label{tab:autoopt-open-stages}
  \begin{tabular}{lll}
    \toprule
    Stage & Open backend & Output check \\
    \midrule
    Fixed primal and dual PEP & Clarabel & primal--dual agreement \\
    Convex ITEM-f design & Clarabel & fixed PEP at recovered coefficients \\
    Local lemniscate design & Ipopt & analytic target and fixed PEP \\
    Global lower-bound pass & SCIP with PSD separation & incumbent, bound, and gap \\
    Final factorized QCQP & SCIP & fixed primal and dual PEP \\
    \bottomrule
  \end{tabular}
\end{table}

\subsection{Numerical comparisons and checks}

For ITEM-f with $L=1$, $\mu=0.1$, and $N=1,\ldots,5$, the unrestricted convex design SDP returned optimal status at each horizon. The largest differences from the analytic objective and coefficients were $1.962\times10^{-11}$ and $2.490\times10^{-10}$, respectively.

For lemniscate acceleration, the published coefficient table for $N=1,\ldots,7$ agrees to its four-decimal precision. Ipopt recovered local designs through $N=25$, with maximum target discrepancy $3.817\times10^{-9}$. Evaluating the analytic dual identities through $N=25$ gave a maximum matrix residual of $1.055\times10^{-14}$.

Table~\ref{tab:autoopt-open-scip} reports the global-search results. Horizons $N=1,2$ use full multiplier and Cholesky support; $N=3,4,5$ use the restricted support described above. All five runs meet the requested $1\%$ relative-gap tolerance.

\begin{table}[h]
  \centering
  \small
  \caption{Open SCIP reproduction of the lemniscate global-search stage.}
  \label{tab:autoopt-open-scip}
  \begin{tabular}{clrrr}
    \toprule
    $N$ & Support & Incumbent & Lower bound & Relative gap \\
    \midrule
    1 & full & 0.1715728696 & 0.1715569603 & $9.27\times10^{-5}$ \\
    2 & full & 0.05770784979 & 0.05770784979 & $0$ \\
    3 & source-style & 0.02561688140 & 0.02561687189 & $3.71\times10^{-7}$ \\
    4 & source-style & 0.01332026836 & 0.01331897935 & $9.68\times10^{-5}$ \\
    5 & source-style & 0.007684506692 & 0.007608556359 & $9.88\times10^{-3}$ \\
    \bottomrule
  \end{tabular}
\end{table}

We checked fixed methods by solving primal and dual PEPs. Recovered algorithm coefficients were also evaluated in separately assembled fixed-method PEPs, and the analytic lemniscate certificate was checked entry by entry. For global runs, checks included the feasible objective, lower bound, relative gap, and retained support. These are numerical comparisons at the stated horizons and tolerances, not formal verification or a certificate of unrestricted global optimality.

\section{Implementation details}
\label{app:implementation-details}

\textsc{Zero}'s harness-agnostic runtime is implemented in Herdr, which
provides a common interface for launching and accessing interactive agent
sessions \citep{herdrdev_herdr}. Agent nodes may return an explicit structured
handoff; when they do not, Herdr derives the node outcome from the agent's final
state. The runtime also maintains the persistent workspace and workflow state,
schedules ready nodes, and routes files and results between them.

We used \textsc{Zero}'s system-augmentation mechanism during its own
development. An early Pi-specific implementation was migrated with
\textsc{Zero}'s assistance to the current Herdr-based runtime, separating the
workflow layer from the underlying agent harness.

\end{document}